\documentclass[11pt,reqno]{amsart}
\usepackage{amssymb}
\usepackage{amsmath}
\usepackage{amsfonts}

\newtheorem{theorem}{Theorem}
\theoremstyle{plain}

\newtheorem{corollary}{Corollary}
\newtheorem{definition}{Definition}
\newtheorem{lemma}{Lemma}

\newtheorem{proposition}{Proposition}
\newtheorem{remark}{Remark}
\newtheorem{example}{Example}
\numberwithin{equation}{section}
\input{tcilatex}
\makeatletter
\@namedef{subjclassname@2020}{2020 Mathematics Subject Classification}
\makeatother

\begin{document}
\title[Nonlinearly damped waves in exterior domains]{Energy decay for the
wave equation in an exterior domain with a localized half linear
damping}
\author{M. Daoulatli}
\address{Basic Sciences department, Preparatory year \& supporting studies,
Imam Abdulrahman Bin Faisal University, Po Box 1982, Dammam 31441, Saudi
Arabia.}
\email[M. Daoulatli]{mdaoulatli@iau.edu.sa}
\date{\today }
\thanks{}

\begin{abstract}
We study the decay of the energy of solutions of the wave equation in an
exterior domain of $\mathbb{R}^{d}$, $d\geq 1$, or on a half-line, with a
localized nonlinear damping which is effective near infinity. The damping
is linear outside a ball, while inside this ball it is given by a monotone
function $g$ with an arbitrary behavior near the origin, which may be
sublinear or superlinear with an arbitrary degeneracy. Under the geometric
control condition, we prove that for all initial data in $H_{0}^{1}\left(
\Omega \right) \times L^{2}\left( \Omega \right) $, without any assumption
on their support, the energy satisfies $E\left( t\right) \leq C\left(
1+E\left( 0\right) +\left\Vert u_{0}\right\Vert _{L^{2}}^{2}\right) /\varphi
\left( t\right) $ for every weight $\varphi $ in an explicit admissible
class. This class is described by an integrability condition involving the
convex conjugate of a function determined by the behavior of $g$ near the
origin. For sublinear dampings $g\left( s\right) \simeq \left\vert s\right\vert
^{p-1}s$, $0<p<1$, we obtain the rate $t^{-1}$ if $p>1/3$, and $t^{-2p/\left(
1-p\right) }$ up to a logarithmic factor otherwise, which improves the known
rates. When $g$ is linearly bounded near the origin, from below and from above,
the estimate is homogeneous and gives the rate $t^{-1}$, as for a linear
damping. The proof combines a weighted
observability estimate for the local energy, a Lyapunov functional in which
the linear part of the damping at infinity is used to control the $L^{2}$
norm of the solution, and a convexity argument for the nonlinear part.
\end{abstract}

\maketitle

\section{Introduction and statement of the results}
\label{sec setting}

We study the decay of the energy of solutions of the wave equation in an
exterior domain, with a localized dissipation which is effective near
infinity. The dissipation is allowed to be nonlinear, with an arbitrary
growth near the origin, in a bounded region, and it is linear outside this
region. Following Jung and Nakao \cite{JN}, we call such a dissipation \emph{%
half-linear}. We first describe the problem and our assumptions.

Let $O$ be a compact domain of $\mathbb{R}^{d}$, $d\geq 1$, with $%
C^{\infty }$ boundary $\Gamma $ and $\Omega =\mathbb{R}^{d}\backslash O$. If 
$d=1$, we also allow $\Omega =\left( -\infty ,b\right) $ or $\Omega =\left(
b,\infty \right) $ with $\left\vert b\right\vert <r_{0}$, where $r_{0}$ is
given in \textbf{(A1)} below; in this case $\Gamma =\left\{ b\right\} $.
If $d\geq 3$, we also allow $O=\emptyset $, that is $\Omega =\mathbb{R}^{d}$
and $\Gamma =\emptyset $ (see Remark \ref{remark Rd}).
Consider the following wave equation with a nonlinear localized damping 
\begin{equation}
\left\{ 
\begin{array}{lc}
\partial _{t}^{2}u-\Delta u+a(x)\rho \left( x,\partial _{t}u\right) =0 & 
\text{in }\mathbb{R}_{+}\times \Omega , \\ 
u=0 & \text{on }\mathbb{R}_{+}\times \Gamma , \\ 
u\left( 0,x\right) =u_{0}\quad \text{ and }\quad \partial _{t}u\left(
0,x\right) =u_{1}, & 
\end{array}%
\right.  \label{system intro}
\end{equation}%
where $\Delta =\func{div}\left( \nabla \cdot \right) $. Throughout the paper we use the following assumptions.

\medskip

\noindent \textbf{(A1)} $a\in L^{\infty }\left( \Omega \right) $ is a
non-negative, uniformly continuous function and there exist $r_{0}>0$ and $%
a_{0}>0$ such that $a\left( x\right) \geq a_{0}$ for $x\in \Omega $, $%
\left\vert x\right\vert \geq r_{0}$. We assume $O\subset B_{r_{0}}$.

\medskip

\noindent \textbf{(A2)} (Geometric control condition) There exists $T_{0}>0$
such that every generalized bicharacteristic of $\partial _{t}^{2}-\Delta $
in $\mathbb{R}\times \Omega $ (in the sense of Melrose and Sj\"{o}strand 
\cite{MS}) meets the set $\mathbb{R}\times \left\{ x\in \Omega ;~a\left(
x\right) >0\right\} $ at some time $t\in \left( 0,T_{0}\right) $. As in \cite%
{blr}, we assume that $\Gamma $ has no contact of infinite order with its
tangents. We set $T_{\ast }=2\max \left( T_{0},r_{0}\right) .$ When $d=1$,
assumption \textbf{(A2)} is automatically satisfied with $T_{0}=4r_{0}$: the
generalized bicharacteristics are the lines $x\pm t$, reflected at the points of $\Gamma $, and a ray starting in $\Omega \cap
\left( -r_{0},r_{0}\right) $ is reflected at most once and reaches the set $%
\left\{ \left\vert x\right\vert \geq r_{0}\right\} $ within time $4r_{0}$.

\medskip

\noindent \textbf{(A3)} There exist $L>0$ and $c_{0}>0$ such that%
\begin{equation}
\rho \left( x,y\right) =\left\{ 
\begin{array}{ll}
g(y), & \left\vert x\right\vert \leq L, \\ 
c_{0}y, & \left\vert x\right\vert >L,%
\end{array}%
\right.   \label{f linear}
\end{equation}%
where $g:\mathbb{R}\longrightarrow \mathbb{R}$ is a continuous, strictly
increasing function, $g(0)=0,$ such that%
\begin{equation}
my^{2}\leq g\left( y\right) y\leq My^{2},~~\left\vert y\right\vert \geq 1,
\label{g first case}
\end{equation}%
for some positive real numbers $m$ and $M$. Replacing $m$ by $\min \left(
m,c_{0}\right) $ and $M$ by $\max \left( M,c_{0}\right) $, we may assume
that $m\leq c_{0}\leq M$. Thus the damping term $a\left( x\right) \rho
\left( x,\partial _{t}u\right) $ is nonlinear in the bounded region $\left\{
\left\vert x\right\vert \leq L\right\} $ and linear outside it. No
assumption is made on the behavior of $g$ near the origin: $g$ may be
sublinear there (for instance $g\left( s\right) =\left\vert s\right\vert
^{p-1}s$ with $0<p<1$), or superlinear with an arbitrary growth. We shall
say that $g$ is \emph{linearly bounded near the origin} if there exists $%
M_{1}>0$ such that $\left\vert g\left( y\right) \right\vert \leq
M_{1}\left\vert y\right\vert $ for $\left\vert y\right\vert \leq 1$; this
holds for instance if $g$ is Lipschitz.

In this case $\rho $ is continuous and nondecreasing with respect to $y$,
and, since $g$ is bounded on $\left[ -1,1\right] $,%
\begin{equation}
\left\vert \rho \left( x,y\right) \right\vert \leq M\max \left( 1,\left\vert
y\right\vert \right) \text{ for }\left\vert x\right\vert \leq L,\qquad \rho
\left( x,y\right) =c_{0}y\text{ for }\left\vert x\right\vert >L,
\label{rho lipschitz}
\end{equation}%
where we have increased $M$ if necessary.

We set%
\begin{equation*}
E_{w}\left( t\right) =\frac{1}{2}\dint_{\Omega }\left( \left\vert \nabla
w\left( t,x\right) \right\vert ^{2}+\left\vert \partial _{t}w\left(
t,x\right) \right\vert ^{2}\right) dx. 
\end{equation*}

\noindent \textbf{Well-posedness and regularity.} Let $\mathcal{H}%
=H_{0}^{1}\left( \Omega \right) \times L^{2}\left( \Omega \right) $. Since $%
\rho $ is continuous and nondecreasing with respect to $y$ and satisfies $%
\left( \ref{rho lipschitz}\right) $, the operator $\left( u,v\right)
\mapsto \left( 0,a\rho \left( \cdot ,v\right) \right) $ is monotone and
continuous on $\mathcal{H}$ (the nonlinear part lives on the bounded set $%
\left\{ \left\vert x\right\vert \leq L\right\} $), and the problem $\left( \ref{system intro}%
\right) $ is well posed in $\mathcal{H}$ by the nonlinear semigroup theory 
\cite{brezis}: for every $\left( u_{0},u_{1}\right) \in \mathcal{H}$ there
exists a unique solution%
\begin{equation*}
u\in C\left( \mathbb{R}_{+};H_{0}^{1}\left( \Omega \right) \right) \cap
C^{1}\left( \mathbb{R}_{+};L^{2}\left( \Omega \right) \right) ,
\end{equation*}%
which depends continuously on the data, and it satisfies the energy identity%
\begin{equation}
E_{u}\left( t\right) +\int_{s}^{t}\int_{\Omega }a\left( x\right) \rho \left(
x,\partial _{t}u\right) \partial _{t}u\,dxd\tau =E_{u}\left( s\right) ,\quad
t\geq s\geq 0.  \label{energy identity}
\end{equation}%
Moreover, for smooth data $\left( u_{0},u_{1}\right) \in \left( H^{2}\left(
\Omega \right) \cap H_{0}^{1}\left( \Omega \right) \right) \times
H_{0}^{1}\left( \Omega \right) $, the solution is smooth,%
\begin{equation*}
u\in L_{loc}^{\infty }\left( \mathbb{R}_{+};H^{2}\left( \Omega \right)
\right) \cap W_{loc}^{1,\infty }\left( \mathbb{R}_{+};H_{0}^{1}\left( \Omega
\right) \right) \cap W_{loc}^{2,\infty }\left( \mathbb{R}_{+};L^{2}\left(
\Omega \right) \right) ,
\end{equation*}%
and it satisfies the higher order energy inequality%
\begin{equation}
E_{\partial _{t}u}\left( t\right) \leq E_{\partial _{t}u}\left( 0\right) =%
\frac{1}{2}\left( \left\Vert \nabla u_{1}\right\Vert
_{L^{2}}^{2}+\left\Vert \Delta u_{0}-a\rho \left( \cdot ,u_{1}\right)
\right\Vert _{L^{2}}^{2}\right) ,\quad t\geq 0.  \label{regularity estimate}
\end{equation}

\medskip

\noindent We now recall known results.

\medskip

\noindent \emph{Linear dissipation.} The study of the behavior of the energy
of solutions of damped wave equations in exterior domains has a long
history. If the damping is linear and $a\left( x\right) \geq \varepsilon
_{0}>0$ near infinity (together with a geometric condition on the damped
region), then $E_{u}\left( t\right) \leq C\left( 1+t\right) ^{-1}$ for data
in $H^{1}\times L^{2}$; this was proved by Nakao \cite{N-MathZ} when $a$ is
also positive near a part of the boundary (Lions' condition) and, under the
geometric control condition of Bardos, Lebeau and Rauch \cite{blr}, for data
in $H_{0}^{1}\left( \Omega \right) \times L^{2}\left( \Omega \right) $, in 
\cite{D2016}. In both cases the constant involves $\left\Vert
u_{0}\right\Vert _{L^{2}}^{2}$. For weighted initial data, Ikehata and
Matsuyama \cite{IM} obtained the faster estimate $E_{u}\left( t\right) \leq
C\left( 1+t\right) ^{-2}$ when $a\equiv 1$. Ikehata \cite{Ik2003} proved the
same rate when $a\left( x\right) \geq \varepsilon _{0}>0$ near infinity and
the obstacle $O$ is star-shaped with respect to the origin, and the same rate
was obtained in \cite{D2016} for exterior domains, $d\geq 2$, under the
geometric control condition and $a\left( x\right) \geq \varepsilon _{0}>0$
near infinity, for initial data such that $\left\Vert d\left( \cdot \right)
\left( u_{1}+au_{0}\right) \right\Vert _{L^{2}}<\infty $, where $d\left(
x\right) =\left\vert x\right\vert $ if $d\geq 3$ and $d\left( x\right)
=\left\vert x\right\vert \ln \left( B\left\vert x\right\vert \right) $ if $%
d=2$. Aloui, Ibrahim and Khenissi \cite{AIK} showed that $E_{u}\left(
t\right) \leq C\left( 1+t\right) ^{-\min \left( 1+\frac{d}{2},\frac{3d}{4}%
\right) }$ for compactly supported initial data, under the geometric control
condition and $a\left( x\right) =1$ near infinity. For other results on the
decay of the total energy we refer to \cite%
{Ik2001,KNO,racke,BN,ono,ITY} and the references therein. The loss with
respect to the exponential decay known in bounded domains comes from the fact
that the total energy does not control the $L^{2}$ norm of the solution.

\medskip

\noindent \emph{Nonlinear dissipation.} In bounded domains, decay rates for
wave equations with a nonlinear damping of arbitrary growth near the origin
are by now well understood. Lasiecka and Tataru \cite{las-tat} showed that
the energy decays like the solution of an ordinary differential equation
determined by a concave function $h$ which captures the behaviour of the
damping near the origin; Martinez \cite{martinez} introduced weighted
integral inequalities, and Alabau-Boussouira \cite{alabau2005,alabau1}
developed an optimal-weight convexity method, which gives optimal or
quasi-optimal rates in terms of the convex conjugate $H^{\ast }$ of $%
h^{-1}$; see also \cite{DLT}. In unbounded domains the situation is
different, because the local energy has to be compared with the volume of
the region where the solution lives. For the Klein--Gordon equation with a
localized nonlinear damping $a\left( x\right) \left\vert \partial
_{t}u\right\vert ^{p-1}\partial _{t}u$, Nakao \cite{N-KG} proved, for
compactly supported data, $E_{u}\left( t\right) \leq C\left( 1+t\right) ^{-%
\frac{2+d-dp}{p-1}}$ if $1<p<1+\frac{2}{d}$ and $E_{u}\left( t\right) \leq
C\left( \ln \left( 2+t\right) \right) ^{-d}$ if $p=1+\frac{2}{d}$. Mochizuki
and Motai \cite{MM} considered the Klein--Gordon and the wave equations in $%
\mathbb{R}^{d}$ with a globally distributed damping $b\left( x,t\right)
\left\vert \partial _{t}u\right\vert ^{p-1}\partial _{t}u$ and weighted
initial data; for the wave equation they obtained a logarithmic decay rate
for $1<p\leq 1+\frac{2\left( 1-\alpha \right) }{d}$ when $b_{1}\left(
1+\left\vert x\right\vert +t\right) ^{-\alpha }\leq b\left( x,t\right) \leq
b_{2}$, $0\leq \alpha <1$, and they showed that the energy does not tend to
zero for a class of small data when $d\geq 2$, $0\leq b\left( x,t\right)
\leq b_{3}\left( 1+\left\vert x\right\vert \right) ^{-\alpha }$ and $p>1+%
\frac{2\left( 1-\alpha \right) }{d-1}$. Todorova and Yordanov \cite{TY}
proved that, for compactly supported data and $d\geq 3$, the energy decays
polynomially if $1<p\leq 1+\frac{1}{d+1}$, and Wakasa and Yordanov \cite{WY}
obtained a polynomial decay rate in one space dimension. In \cite{D2018},
for a localized damping $a\left( x\right) \left\vert \partial
_{t}u\right\vert ^{p-1}\partial _{t}u$, $1<p<1+\frac{2}{d}$, with $a\geq \varepsilon _{0}>0$ near
infinity, under the geometric control condition and for compactly supported
smooth data, it is shown that $E_{u}\left( t\right) \leq C\left( 1+t\right)
^{-\gamma }$ for every $0<\gamma <\min \left( \frac{2p}{p+3},\frac{d+2-dp}{%
p-1},\frac{2^{\ast }-2p}{p-1}\right) $, where $2^{\ast }=\frac{2d}{d-2}$ if $d\geq 3$ and $%
2^{\ast }=2\left( p+1\right) $ if $d\leq 2$. In all these results the damping is
of power type $\left\vert \partial _{t}u\right\vert ^{p-1}\partial _{t}u$, $%
p>1$, on its whole support, and the data are compactly supported or
weighted; the rates, and the admissible range of $p$, depend on the
dimension.

\medskip

\noindent \emph{Half-linear dissipation.} Jung and Nakao \cite{JN}
introduced half-linear dissipations as an intermediate situation: the
damping may be nonlinear in a bounded region, where the problem behaves as
in a bounded domain, and it is linear near infinity, where the low
frequency analysis of the linear case applies; as noted in \cite{NB}, the
linearity near infinity is essentially used to control the $L^{2}$ norm of
the solution. The most complete result in this direction is due to Nakao and
Bae \cite{NB}, who also allow a nonlinear boundary dissipation on a part of
the boundary; we describe it without boundary dissipation. They assume that 
$\rho \left( x,v\right) =a\left( x\right) v$ for $\left\vert x\right\vert
\geq R$ and that, for $\left\vert x\right\vert \leq R$,%
\begin{equation*}
k_{0}a\left( x\right) \left\vert v\right\vert ^{p+1}\leq \rho \left(
x,v\right) v\leq k_{1}a\left( x\right) \left( \left\vert v\right\vert
^{p+1}+\left\vert v\right\vert ^{2}\right) \text{ if }\left\vert
v\right\vert \leq 1,\quad 0<p<\infty ,
\end{equation*}%
(we use our notation: the exponent $p$ here corresponds to $p+1$ in \cite{NB}, so that $p=1$ is the linear case and $0<p<1$ the sublinear one)
with a polynomial growth for $\left\vert v\right\vert \geq 1$, and that $%
a\geq \varepsilon _{0}>0$ near infinity and on a neighborhood $\omega $ of $%
\Gamma \left( x_{0}\right) =\left\{ x\in \Gamma ;\left( x-x_{0}\right) \cdot
\nu \left( x\right) >0\right\} $ for some $x_{0}\in \mathbb{R}^{d}$, $d\geq
2 $ (a multiplier-type condition; no condition is imposed on the shape of
the obstacle). They proved \cite[Theorem 2.1]{NB} that%
\begin{equation*}
E_{u}\left( t\right) \leq C\left( Q_{0}+\left\Vert u_{0}\right\Vert
_{L^{2}}^{2}\right) \left( 1+t\right) ^{\nu -1},\qquad \left\Vert u\left(
t\right) \right\Vert _{L^{2}}^{2}\leq C\left( Q_{0}+\left\Vert
u_{0}\right\Vert _{L^{2}}^{2}\right) \left( 1+t\right) ^{\nu },
\end{equation*}%
where $Q_{0}$ depends nonlinearly on $E_{u}\left( 0\right) $. When the
damping is linearly bounded for $\left\vert v\right\vert \geq 1$, $\nu
=\left\vert p-1\right\vert /\left( p+1\right) $, $Q_{0}$ depends only on $%
E_{u}\left( 0\right) $, and the estimate holds for all data in $%
H_{0}^{1}\left( \Omega \right) \times L^{2}\left( \Omega \right) $ \cite[%
Remark (2) after Theorem 2.1]{NB}; this gives $E_{u}\left( t\right) \lesssim
t^{-2/\left( p+1\right) }$ if $p\geq 1$ and $E_{u}\left( t\right) \lesssim
t^{-2p/\left( p+1\right) }$ if $0<p<1$. The decay comes
from the damping on $\omega $, which is used to control the energy and may
be degenerate there. This result extends the one of Jung and Nakao \cite{JN}
(see the description in \cite[Section 1]{N-Kirchhoff} and \cite[Section 1]%
{NB}), where $p\geq 1$ and the data are in $\left( H^{2}\cap
H_{0}^{1}\right) \times H_{0}^{1}$, and it was extended by Li, Chai and Wu 
\cite{LCW} to the wave equation with variable coefficients, with the same
rate $t^{-2/\left( p+1\right) }$ for $p\geq 1$ when the damping is linearly
bounded for $\left\vert v\right\vert \geq 1$ (for data in $\left( H^{2}\cap
H_{0}^{1}\right) \times H_{0}^{1}$, $d\geq 3$). When, in addition, $\partial _{v}\rho \left( x,v\right) \geq
\varepsilon _{0}>0$ on $\omega $, so that the damping is linearly bounded
from below on the whole region used to control the energy, Nakao \cite%
{N-Kirchhoff} obtained the rate $\left( 1+t\right) ^{-1}$ for small
solutions of the Kirchhoff-type quasilinear wave equation. A linear localized
dissipation together with a boundary dissipation was treated in \cite{BN}.

\medskip

\noindent \emph{Statement of the results.} In order to characterize decay rates for the energy, we need to introduce
several special functions, which depend on the growth of $g$ near the
origin. According to \cite{las-tat} there exists a concave, continuous,
strictly increasing function $h,$ linear at infinity, with $h(0)=0,$ such
that%
\begin{equation}
h\left( g\left( s\right) s\right) \geq \epsilon _{0}\left( \left\vert
s\right\vert ^{2}+\left\vert g\left( s\right) \right\vert ^{2}\right)
,~\left\vert s\right\vert \leq 1,  \label{h defin}
\end{equation}%
where $\epsilon _{0}$ is a positive constant. Note that $h^{-1}$ is convex
on $\mathbb{R}_{+}.$

\noindent \textbf{(A4) }There exists $0<s_{0}\leq 1$ such that the function $%
h^{-1}$ belongs to $C^{2}\left( (0,s_{0}]\right) $ and is strictly convex on 
$\left[ 0,s_{0}\right] $. In addition we suppose that 
\begin{equation}
\begin{array}{c}
\underset{s\rightarrow 0^{+}}{\lim }s^{i-1}\left( h^{-1}\right) ^{(i)}\left(
s\right) =0,\text{ for }i=1,2,%
\end{array}
\label{assumption1}
\end{equation}%
and that there exists $\beta _{0}>0$ such that 
\begin{equation}
\begin{array}{l}
\left( h^{-1}\right) ^{\prime }\left( s\right) \leq \beta _{0}s\left(
h^{-1}\right) ^{\prime \prime }\left( s\right) ,\text{ for all }s\in
(0,s_{0}].%
\end{array}
\label{assumption2}
\end{equation}

Let 
\begin{equation}
\begin{array}{c}
H\left( x\right) =\left\{ 
\begin{array}{ll}
h^{-1}\left( x\right) & \text{on }\mathbb{R}_{+} \\ 
+\infty & \text{on }\mathbb{R}_{-}^{\ast }.%
\end{array}%
\right.%
\end{array}
\label{H definition}
\end{equation}%
The function $H$ is convex, proper and lower semicontinuous. We denote by $%
H^{\ast }$ its convex conjugate, $H^{\ast }\left( y\right) =\underset{x\in 
\mathbb{R}}{\sup }\left( xy-H\left( x\right) \right) $. Under (A4),
according to \cite{alabau1}, since $h^{-1}$ is a strictly convex $C^{1}$
function on $\left[ 0,s_{0}\right] $ such that $h^{-1}\left( 0\right)
=\left( h^{-1}\right) ^{\prime }\left( 0\right) =0$, we have%
\begin{equation}
\begin{array}{c}
H^{\ast }\left( y\right) =y\left( \left( h^{-1}\right) ^{\prime }\right)
^{-1}\left( y\right) -h^{-1}\left( \left( \left( h^{-1}\right) ^{\prime
}\right) ^{-1}\left( y\right) \right) ,~\text{on }\left[ 0,\left(
h^{-1}\right) ^{\prime }\left( s_{0}\right) \right] .%
\end{array}
\label{convex conjugate}
\end{equation}%
Moreover, Young's inequality $xy\leq H\left( x\right) +H^{\ast }\left(
y\right) $ holds for all $x,y\geq 0$ \cite{rockfellar}. Since $H\left(
0\right) =0$, $H^{\ast }\geq 0$ on $\mathbb{R}_{+}$. Finally we set%
\begin{equation*}
\mathcal{E}_{0}=E_{u}\left( 0\right) +\left\Vert u_{0}\right\Vert
_{L^{2}}^{2}. 
\end{equation*}

We first define the class of weights we use.

\begin{definition}
\label{def admissible}We say that $\varphi :\mathbb{R}_{+}\rightarrow \left(
0,\infty \right) $ is an admissible weight if $\varphi \in C^{2}\left( 
\mathbb{R}_{+}\right) $ and

\begin{enumerate}
\item[(i)] $\varphi ^{\prime }>0$ and $\varphi ^{\prime \prime }\leq 0$ on $%
\mathbb{R}_{+}$;

\item[(ii)] there exists $M_{\varphi }\geq 0$ such that $-\varphi ^{\prime
\prime }\left( t\right) \leq M_{\varphi }\varphi ^{\prime }\left( t\right) $
for all $t\geq 0$;

\item[(iii)] $\underset{t\rightarrow \infty }{\lim }\varphi \left( t\right)
=\infty $ and $\underset{t\rightarrow \infty }{\lim }\dfrac{\varphi ^{\prime
}\left( t\right) }{\varphi \left( t\right) }=0$.
\end{enumerate}
\end{definition}

\begin{theorem}
\label{main theorem}Assume \textbf{(A1)}, \textbf{(A2)} and \textbf{(A3)}. Let $h$ be as in $\left( \ref{h defin}%
\right) $ and let $\varphi $ be an admissible weight. We assume that for
every $\kappa >0$ there exists $t_{\kappa }\geq 0$ such that 
\begin{equation}
\begin{array}{c}
\dint_{t_{\kappa }}^{\infty }\varphi \left( s\right) H^{\ast }\left( \kappa 
\frac{\varphi ^{\prime }\left( s\right) }{\varphi \left( s\right) }\right)
ds<\infty .%
\end{array}
\label{beta assumption 1}
\end{equation}%
Then there exists a positive constant $C$, depending on $\Omega $, $a$, $L$, 
$c_{0}$, $g$, $h$, $\epsilon _{0}$ and $\varphi $, but not on the initial
data, such that, for all $U_{0}=\left( u_{0},u_{1}\right) \in
H_{0}^{1}\left( \Omega \right) \times L^{2}\left( \Omega \right) ,$ the
solution $U\left( t\right) =\left( u\left( t\right) ,\partial _{t}u\left(
t\right) \right) $ of the system $\left( \ref{system intro}\right) $
satisfies%
\begin{equation}
\begin{array}{l}
E_{u}\left( t\right) \leq C\left( 1+\mathcal{E}_{0}\right) \left( \varphi
\left( t\right) \right) ^{-1},~t\geq 0.%
\end{array}
\label{energy decay rate}
\end{equation}
\end{theorem}

\begin{remark}[On the statement]
\label{rem statement}\textrm{(1) \emph{Why the damping is assumed linear near infinity.} The
multiplier }$\varphi ^{\prime }u$\textrm{\ produces the term }$\varphi
^{\prime }\int_{\left\vert x\right\vert >L}a\rho \left( x,\partial
_{t}u\right) u\,dx$\textrm{. Since }$\rho \left( x,y\right) =c_{0}y$%
\textrm{\ there, it equals }$\frac{%
c_{0}}{2}\varphi ^{\prime }\frac{d}{dt}\int_{\left\vert x\right\vert
>L}a\left\vert u\right\vert ^{2}dx$\textrm{\ and is put into the functional }%
$X$\textrm{\ (see }$\left( \ref{X def}\right) $\textrm{); this is the only
place where the linearity of }$\rho $\textrm{\ for }$\left\vert
x\right\vert >L$\textrm{\ is used. If }$c_{0}y$\textrm{\ is replaced by a
nonlinear function }$f\left( y\right) $\textrm{, this term must be absorbed by Young's inequality.
The only available negative terms are the dissipation }$\varphi D$\textrm{\
and, if one adds }$k_{1}\xi \int a\left\vert u\right\vert ^{2}$\textrm{\
with }$\xi =\int_{t}^{\infty }\left( \varphi ^{\prime \prime }\right)
^{2}/\varphi ^{\prime }$\textrm{, the term }$k_{1}\frac{\left( \varphi
^{\prime \prime }\right) ^{2}}{\varphi ^{\prime }}\int a\left\vert
u\right\vert ^{2}$\textrm{. Since }$\varphi ^{\prime }\left\vert f\left(
y\right) u\right\vert \leq \eta \frac{\left( \varphi ^{\prime \prime
}\right) ^{2}}{\varphi ^{\prime }}\left\vert u\right\vert ^{2}+\frac{\left(
\varphi ^{\prime }\right) ^{3}}{4\eta \left( \varphi ^{\prime \prime
}\right) ^{2}}Cf\left( y\right) y$\textrm{, this closes only if }$\left(
\varphi ^{\prime }\right) ^{3}\leq C\varphi \left( \varphi ^{\prime \prime
}\right) ^{2}$\textrm{, which fails for }$\varphi =\left( 1+t\right)
^{\alpha }$\textrm{, }$\varphi =\log \left( e+t\right) $\textrm{\ and all
the usual weights (for }$\left( 1+t\right) ^{\alpha }$\textrm{\ the two
sides are }$t^{3\alpha -3}$\textrm{\ and }$t^{3\alpha -4}$\textrm{). In \cite%
{D} this was overcome thanks to the superlinear growth }$\left\vert
y\right\vert ^{p+1}$\textrm{, }$p>1$\textrm{; for a damping which is
linearly bounded at infinity, Young's inequality has exponents }$\left(
2,2\right) $\textrm{\ and gives no gain.}

\textrm{(2) Neither \textbf{(A4)} nor }$\left( \ref{convex conjugate}\right) 
$\textrm{\ is used in the proof of Theorem \ref{main theorem} (they are used
only for the weights of Corollary \ref{corollary ode} and in the examples), only Young's inequality }$xy\leq H\left(
x\right) +H^{\ast }\left( y\right) $\textrm{; and }$\left( \ref{beta
assumption 1}\right) $\textrm{\ is used for one value of }$\kappa $\textrm{,
see }$\left( \ref{kappa}\right) $\textrm{. No compactness of the support of
the data is needed.}
\end{remark}

\begin{remark}
\label{remark Rd}\textrm{(The case }$\Omega =\mathbb{R}^{d}$\textrm{.) If }$%
d\geq 3$\textrm{, Theorem \ref{main theorem} and its proof remain valid for }%
$\Omega =\mathbb{R}^{d}$\textrm{\ (no obstacle). Indeed, \textbf{(A2)} is
then automatically satisfied with }$T_{0}=2r_{0}$\textrm{, since the
bicharacteristics are straight lines which reach }$\left\{ \left\vert
x\right\vert \geq r_{0}\right\} \subset \left\{ a>0\right\} $\textrm{\
within time }$2r_{0}$\textrm{; the local Poincar\'{e} inequality }$\left( 
\ref{poincare}\right) $\textrm{\ follows from the Sobolev embedding }$%
H^{1}\left( \mathbb{R}^{d}\right) \hookrightarrow L^{\frac{2d}{d-2}}\left( 
\mathbb{R}^{d}\right) $\textrm{\ and H\"{o}lder's inequality; and the proof
of the observability estimate of \cite[Proposition 2]{D2018} applies without change (there is
no boundary, so that only interior microlocal defect measures are needed).
For }$\Omega =\mathbb{R}^{d}$\textrm{, }$d\leq 2$\textrm{, the inequality }$%
\left( \ref{poincare}\right) $\textrm{\ fails (constants are limits of
functions with small gradient), and this case is not covered by our proof.}
\end{remark}

A natural choice of admissible weight is given by a first order differential
equation.

\begin{corollary}
\label{corollary ode}Under the assumptions of Theorem \ref{main theorem},
assume moreover that \textbf{(A4)} holds. Let $\beta \geq \beta _{0}$ and let 
$\varphi $ be the solution of the ODE%
\begin{equation}
\begin{array}{l}
\dfrac{d\varphi }{dt}-\varphi \left( h^{-1}\right) ^{\prime }\left( \varphi
^{-\beta }\right) =0,~0<\varphi ^{-\beta }\left( 0\right) \leq s_{0}.%
\end{array}
\label{ode theorem 1}
\end{equation}%
Then $\varphi $ is an admissible weight (Lemma \ref{proposition phi}).
Consequently, if $\left( \ref{beta assumption 1}\right) $ holds, then $%
\left( \ref{energy decay rate}\right) $ holds for all $\left(
u_{0},u_{1}\right) \in H_{0}^{1}\left( \Omega \right) \times L^{2}\left(
\Omega \right) $, with a constant $C$ depending on $\Omega $, $a$, $L$, $%
c_{0}$, $g$, $h$, $\beta $ and $\varphi \left( 0\right) $.
\end{corollary}

\medskip

\noindent \emph{Discussion of the results.} Theorem \ref{main theorem}
shows that, for a half-linear damping whose nonlinear part $g$ has an
arbitrary growth near the origin, under the geometric control condition and
for all data in $H_{0}^{1}\left( \Omega \right) \times L^{2}\left( \Omega
\right) $, without any assumption on their support, the energy decays like $%
\left( \varphi \left( t\right) \right) ^{-1}$, with a constant affine in $%
E_{u}\left( 0\right) +\left\Vert u_{0}\right\Vert _{L^{2}}^{2}$, for every weight $\varphi $ in an explicit admissible class, characterized
by the integrability of $\varphi H^{\ast }\left( \kappa \varphi ^{\prime
}/\varphi \right) $. A natural choice of $\varphi $ is the solution of a
first order differential equation (Corollary \ref{corollary ode}), and
weights with logarithmic corrections are also allowed. In particular
(Section \ref{sec examples}):

\begin{itemize}
\item if $g\left( s\right) s\simeq \left\vert s\right\vert ^{p+1}$ and $%
\left\vert g\left( s\right) \right\vert \lesssim \left\vert s\right\vert
^{p}$ near the origin with $\frac{1}{3}<p<1$ (sublinear dampings), we
obtain the rate $t^{-1}$; if $0<p\leq \frac{1}{3}$, we obtain $t^{-2p/\left(
1-p\right) }\left( \ln t\right) ^{1+\varepsilon }$ for every $\varepsilon
>0$;

\item if $g\left( s\right) s\simeq \left\vert s\right\vert ^{p+1}$ near the
origin with $1\leq p<3$, or more generally if $g\left( s\right) s\geq
\left\vert s\right\vert ^{4-\alpha }$ near $0$ for some $\alpha \in \left(
0,2\right) $, we obtain the rate $t^{-1}$ of the linear case;

\item if $g\left( s\right) s\simeq \left\vert s\right\vert ^{p+1}$ with $%
p\geq 3$, we obtain $t^{-2/\left( p-1\right) }\left( \ln t\right)
^{1+\varepsilon }$ for
every $\varepsilon >0$;

\item for exponentially degenerate dampings we obtain logarithmic rates;

\item when $g$ is bounded from below by a linear function near the origin,
the estimate is homogeneous, $E_{u}\left( t\right) \leq C\mathcal{E}%
_{0}/\varphi \left( t\right) $ (Remark \ref{remark homogeneous}).
\end{itemize}

Let us compare with the result of Nakao and Bae \cite{NB} (and \cite{JN,LCW}%
), in the case where the damping is linearly bounded for large velocities.
We write $g\left( s\right) s\simeq \left\vert s\right\vert ^{p+1}$ near
the origin, $p>0$, and state the rates of \cite{NB} in this notation. Both results hold for data in $H_{0}^{1}\left( \Omega
\right) \times L^{2}\left( \Omega \right) $, without assumption on their
support, with a constant depending on $E_{u}\left( 0\right) $ and on $%
\left\Vert u_{0}\right\Vert _{L^{2}}^{2}$ (in \cite{NB}, $Q_{0}\leq C\left(
1+E_{u}\left( 0\right) \right) $ since the exponents of $E_{u}\left(
0\right) $ in $Q_{0}$ do not exceed $1$). For $p=1$ both give $t^{-1}$. For $%
1<p<3$ we obtain $t^{-1}$ instead of $t^{-2/\left( p+1\right) }$, and for $%
p\geq 3$ we obtain $t^{-2/\left( p-1\right) }\left( \ln t\right)
^{1+\varepsilon }$ instead of $t^{-2/\left( p+1\right) }$. For sublinear
dampings, $0<p<1$, \cite{NB} gives $t^{-2p/\left( p+1\right) }$, while we
obtain $t^{-1}$ for $\frac{1}{3}<p<1$ and $t^{-2p/\left( 1-p\right) }\left(
\ln t\right) ^{1+\varepsilon }$ for $0<p\leq \frac{1}{3}$ (Example \ref%
{example sublinear}), which is faster in both cases. Moreover we allow an arbitrary growth of $g$
near the origin, for instance exponentially degenerate dampings. For smooth
boundaries, the geometric control condition is weaker than the
multiplier-type condition of \cite{NB}, and we also treat $d=1$. On the other hand, we do not treat dampings which are superlinear for large
velocities, which are allowed in \cite{NB,LCW}, and
we use the smoothness of the boundary required by the propagation of
singularities \cite{MS,blr}. Finally, in the spirit of
\cite{N-Kirchhoff}, when the region where the damping is linear controls the
energy by itself, the degeneracy of $g$ plays no role and we obtain the
homogeneous rate $t^{-1}$ for every $g$ (Remark \ref{remark linear control}).
Our result is therefore mainly of interest when the nonlinear part of the
damping is needed to satisfy the geometric control condition, for instance
for trapping obstacles.

\medskip

\noindent \emph{Method.} The proof follows the approach of \cite{D,DC}. We
show that $\int_{0}^{\infty }\varphi ^{\prime }E_{u}\,dt$ is finite, by
means of a Lyapunov functional equivalent to $\varphi E_{u}$, built with
the multiplier $\varphi ^{\prime }u$. Two points are specific to the
exterior problem. First, the local energy is controlled by the
observability estimate of \cite[Proposition 2]{D2018}, which holds only up to a small multiple of
the total energy, so the full energy has to be recovered through the
multiplier. Second, this multiplier produces the term $\varphi ^{\prime
}\int a\rho \left( x,\partial _{t}u\right) u\,dx$, whose part near
infinity cannot be absorbed by the dissipation, since the $L^{2}$ norm of $%
u$ does not decay. This is where the half-linear structure is used: for a
linear damping $c_{0}\partial _{t}u$ near infinity this part is the exact
derivative $\frac{c_{0}}{2}\frac{d}{dt}\int_{\left\vert x\right\vert
>L}a\left\vert u\right\vert ^{2}dx$, which we include in the functional; the
$L^{2}$ norm of $u_{0}$ then appears only at the initial time. Near the
obstacle, the term involving $g$ is handled by a local Poincar\'{e}
inequality, and the nonlinear part of the damping by Jensen's inequality and
the Young inequality associated with $H^{\ast }$, as in \cite%
{alabau2005,alabau1}. We explain in Remark \ref{rem statement} why the
method does not extend directly to a nonlinear damping near infinity.

\medskip

\noindent \emph{Organization of the paper.} Examples of decay rates are
given in Section \ref{sec examples}. Section \ref{sec prelim} contains
preliminary results on the solutions and on admissible weights, and Section 
\ref{sec obs} the weighted observability estimate. Theorem \ref{main theorem}
is proved in Section \ref{sec proof}.

\subsection{Some examples of decay rates}
\label{sec examples}

The examples below are those of \cite{DC}: since the decay rate in Theorem \ref{main theorem} depends only on the behavior of $g$ near the origin, through $h$ and $H^{\ast }$, the same choices of weights give the same rates here.

We give some examples of feedback growths together with the resulting energy
decay rates obtained by applying our results. For clarity of exposition we
deal with dampings which satisfy strict bounds, i.e. by saying $g(s)s\simeq
\theta (s)$ we mean that there are constants $c_{1},c_{2}>0$ such that $%
c_{1}\theta (s)\leq g(s)s\leq c_{2}\theta (s)$. Multiplicative constants in $h$ only
change the constants in the estimates and do not affect the decay rates
below. In the sequel $\tilde{C}$ denotes a generic positive constant which
is independent of the initial data. When we use the ODE $\left( \ref{ode
theorem 1}\right) $, we assume that $\varphi \left( 0\right) $ satisfies the
condition there. In Examples \ref{example linear like}, \ref{example
polynomial}, \ref{example:exp at origin} and \ref{example:exp exp at origin}%
, $g$ is assumed to be linearly bounded near the origin, with constant $%
M_{1}$; sublinear dampings are treated in Example \ref{example sublinear}.

In Examples \ref{example polynomial}--\ref{example:exp exp at origin}, $%
h^{-1}$ is given on $\left[ 0,s_{0}\right] $ by an explicit strictly convex
function $\varrho _{0}$ with $\varrho _{0}\left( 0\right) =\varrho _{0}^{\prime
}\left( 0\right) =0$, and we extend it to $\mathbb{R}_{+}$ by its tangent
line at $s_{0}$, that is $h^{-1}\left( s\right) =\varrho _{0}\left(
s_{0}\right) +\varrho _{0}^{\prime }\left( s_{0}\right) \left( s-s_{0}\right) $
for $s\geq s_{0}$. The function so obtained is convex, increasing and linear
at infinity, so that $h$ is concave, increasing and linear at infinity. If $%
g\left( s\right) s\geq \varrho _{0}\left( s^{2}\right) $ for $s^{2}\leq s_{0}$,
then $h\left( g\left( s\right) s\right) \geq s^{2}$ for $\left\vert
s\right\vert \leq s_{1}=\sqrt{s_{0}}$; for $s_{1}\leq \left\vert
s\right\vert \leq 1$, the monotonicity of $g$ gives $g\left( s\right) s\geq
g\left( \pm s_{1}\right) \left( \pm s_{1}\right) \geq \varrho _{0}\left(
s_{1}^{2}\right) $, hence $h\left( g\left( s\right) s\right) \geq
s_{1}^{2}\geq s_{1}^{2}s^{2}$. Since $\left\vert g\left( s\right)
\right\vert \leq M_{1}\left\vert s\right\vert $, $\left( \ref{h defin}%
\right) $ then holds with $\epsilon _{0}=\frac{s_{1}^{2}}{1+M_{1}^{2}}$.

Before giving some examples, we give a sufficient condition for the
assumption $\left( \ref{beta assumption 1}\right) $.

\begin{lemma}
\label{lemma integrability}We assume that the assumption (A4) holds. Let $%
\beta >1,$ $\beta \geq \beta _{0},$ and let $\varphi $ be the solution of $%
\left( \ref{ode theorem 1}\right) $. We suppose that for every $\kappa >0$
there exist $C_{\kappa }>0$ and $0<r_{\kappa }\leq s_{0}$ with $C_{\kappa
}r_{\kappa }\leq s_{0}$ such that 
\begin{equation}
\begin{array}{c}
\left( h^{-1}\right) ^{\prime }\left( s\right) \leq \frac{1}{\kappa }\left(
h^{-1}\right) ^{\prime }\left( C_{\kappa }s\right) \text{ on }(0,r_{\kappa
}].%
\end{array}
\label{doubling}
\end{equation}%
Then the assumption $\left( \ref{beta assumption 1}\right) $ holds.
\end{lemma}

\begin{proof}
Let $\kappa >0$. By Lemma \ref{proposition phi} below, $\varphi $ is
increasing and $\underset{t\rightarrow \infty }{\lim }\varphi \left(
t\right) =\infty $, so we can choose $t_{\kappa }\geq 0$ such that%
\begin{equation*}
\begin{array}{c}
0<\varphi ^{-\beta }\left( t\right) \leq r_{\kappa },\text{ for all }t\geq
t_{\kappa }.%
\end{array}%
\end{equation*}%
For $s\geq t_{\kappa }$, using $\left( \ref{ode theorem 1}\right) $ and $%
\left( \ref{doubling}\right) $, we get%
\begin{equation*}
\begin{array}{c}
\kappa \frac{\varphi ^{\prime }\left( s\right) }{\varphi \left( s\right) }%
=\kappa \left( h^{-1}\right) ^{\prime }\left( \varphi ^{-\beta }\left(
s\right) \right) \leq \left( h^{-1}\right) ^{\prime }\left( C_{\kappa
}\varphi ^{-\beta }\left( s\right) \right) \leq \left( h^{-1}\right)
^{\prime }\left( s_{0}\right) .%
\end{array}%
\end{equation*}%
Thanks to $\left( \ref{convex conjugate}\right) $, the fact that $h^{-1}\geq
0$ and the monotonicity of $\left( \left( h^{-1}\right) ^{\prime }\right)
^{-1}$, we see that%
\begin{equation*}
\begin{array}{l}
\smallskip \varphi \left( s\right) H^{\ast }\left( \kappa \frac{\varphi
^{\prime }\left( s\right) }{\varphi \left( s\right) }\right) \leq \kappa
\varphi ^{\prime }\left( s\right) \left( \left( h^{-1}\right) ^{\prime
}\right) ^{-1}\left( \kappa \frac{\varphi ^{\prime }\left( s\right) }{%
\varphi \left( s\right) }\right) \\ 
\smallskip \leq \kappa \varphi ^{\prime }\left( s\right) \left( \left(
h^{-1}\right) ^{\prime }\right) ^{-1}\left( \left( h^{-1}\right) ^{\prime
}\left( C_{\kappa }\varphi ^{-\beta }\left( s\right) \right) \right) \\ 
\leq \kappa C_{\kappa }\dfrac{\varphi ^{\prime }\left( s\right) }{\varphi
^{\beta }\left( s\right) },\text{ for all }s\geq t_{\kappa }.%
\end{array}%
\end{equation*}%
Integrating the estimate above between $t_{\kappa }$ and infinity and using
the fact that $\beta >1,$ we obtain%
\begin{equation*}
\begin{array}{c}
\dint_{t_{\kappa }}^{\infty }\varphi \left( s\right) H^{\ast }\left( \kappa 
\frac{\varphi ^{\prime }\left( s\right) }{\varphi \left( s\right) }\right)
ds\leq \frac{\kappa C_{\kappa }}{\beta -1}\varphi ^{1-\beta }\left(
t_{\kappa }\right) <\infty .%
\end{array}%
\end{equation*}
\end{proof}

\begin{example}
\label{example linear like}Suppose that there exists $0<\alpha <2$ such that 
$\underset{s\rightarrow 0^{\pm }}{\lim }\frac{g\left( s\right) s}{\left\vert
s\right\vert ^{4-\alpha }}=\infty .$ Then there exists $0<s_{1}\leq 1$ such
that%
\begin{equation}
\begin{array}{c}
g\left( s\right) s\geq \left\vert s\right\vert ^{4-\alpha },\text{ for all }%
s\in \lbrack -s_{1},s_{1}].%
\end{array}
\label{example 1 lower bound}
\end{equation}%
We set $q=\frac{4-\alpha }{2}\in \left( 1,2\right) $ and we take $h\left(
s\right) =s^{1/q}$ for $0\leq s\leq 1$, extended linearly for $s\geq 1$ with
slope $h^{\prime }\left( 1\right) =\frac{1}{q}$; since $\frac{1}{q}<1$, the
function $h$ is concave and strictly increasing on $\mathbb{R}_{+}$.

\emph{Condition (\ref{h defin}).} Since $\left\vert g\left( s\right)
\right\vert \leq M_{1}\left\vert s\right\vert $, we have $s^{2}+g\left(
s\right) ^{2}\leq \left( 1+M_{1}^{2}\right) s^{2}$. For $\left\vert
s\right\vert \leq s_{1}$, $\left( \ref{example 1 lower bound}\right) $ gives 
$h\left( g\left( s\right) s\right) \geq h\left( \left\vert s\right\vert
^{2q}\right) =s^{2}$. For $s_{1}\leq \left\vert s\right\vert \leq 1$, the
monotonicity of $g$ gives $g\left( s\right) s\geq g\left( s_{1}\right)
s_{1}\geq s_{1}^{2q}$ (and similarly for $s<0$), hence $h\left( g\left(
s\right) s\right) \geq s_{1}^{2}\geq s_{1}^{2}s^{2}$. Thus (\ref{h defin})
holds with $\epsilon _{0}=\frac{s_{1}^{2}}{1+M_{1}^{2}}$.

\emph{Assumption (A4).} On $\left[ 0,1\right] $ we have $h^{-1}\left(
s\right) =s^{q}$, which is $C^{\infty }$ on $(0,1]$ and strictly convex
since $q>1$. Moreover $s^{i-1}\left( h^{-1}\right) ^{\left( i\right) }\left(
s\right) =q\left( q-1\right) \cdots \left( q-i+1\right) s^{q-1}\rightarrow 0$
as $s\rightarrow 0$, for $i=1,2$, and%
\begin{equation*}
\begin{array}{c}
\frac{\left( h^{-1}\right) ^{\prime }\left( s\right) }{s\left( h^{-1}\right)
^{\prime \prime }\left( s\right) }=\frac{1}{q-1}=\frac{2}{2-\alpha }.%
\end{array}%
\end{equation*}%
Hence (A4) holds with $s_{0}=1$ and $\beta _{0}=\frac{2}{2-\alpha }>1$.

\emph{The ODE.} Taking $\beta =\beta _{0}$, we have $\beta \left( q-1\right)
=1$, so that the ODE 
\begin{equation*}
\begin{array}{l}
\dfrac{d\varphi }{dt}-\varphi \left( h^{-1}\right) ^{\prime }\left( \varphi
^{-\frac{2}{2-\alpha }}\right) =0%
\end{array}%
\end{equation*}%
reduces to $\varphi ^{\prime }=q\varphi ^{1-\beta \left( q-1\right) }=q=%
\frac{4-\alpha }{2}$, hence $\varphi \left( t\right) =\varphi \left(
0\right) +\frac{4-\alpha }{2}t$.

\emph{Condition (\ref{beta assumption 1}).} We have $\beta =\frac{2}{%
2-\alpha }>1$ and $\left( h^{-1}\right) ^{\prime }\left( Cs\right)
=C^{q-1}\left( h^{-1}\right) ^{\prime }\left( s\right) $, so $\left( \ref%
{doubling}\right) $ holds with $C_{\kappa }=\max \left( 1,\kappa ^{1/\left(
q-1\right) }\right) $ and $r_{\kappa }=1/C_{\kappa }$, and Lemma \ref{lemma
integrability} applies. (One can also check it directly: $H^{\ast }\left(
y\right) =\left( q-1\right) \left( y/q\right) ^{q/\left( q-1\right) }$ near $%
0$, so that $\varphi \left( s\right) H^{\ast }\left( \kappa \frac{\varphi
^{\prime }\left( s\right) }{\varphi \left( s\right) }\right) $ behaves like $%
s^{1-\frac{q}{q-1}}=s^{-\frac{2}{2-\alpha }}$, which is integrable at
infinity.) Consequently, by Corollary \ref{corollary ode}, 
\begin{equation*}
\begin{array}{l}
E_{u}(t)\leq \tilde{C}\left( 1+\mathcal{E}_{0}\right) \left( t+1\right)
^{-1},\qquad t\geq 0.%
\end{array}%
\end{equation*}

\emph{Comments.} (i) Taking $\beta >\beta _{0}$ would give $\varphi \left(
t\right) \sim t^{1/\left( \beta \left( q-1\right) \right) }$, a slower rate,
so $\beta =\beta _{0}$ is the best choice. (ii) Only the lower bound $\left( %
\ref{example 1 lower bound}\right) $ was used; hence the same conclusion
holds under the weaker assumption $\underset{s\rightarrow 0}{\lim \inf }%
\frac{g\left( s\right) s}{\left\vert s\right\vert ^{4-\alpha }}>0$ for some $%
\alpha \in \left( 0,2\right) $ (replace $h^{-1}$ by $c\,h^{-1}$ for a
suitable constant $c>0$). (iii) The case $\alpha \geq 2$ cannot occur, since 
$g\left( s\right) s\leq M_{1}s^{2}$ for $\left\vert s\right\vert \leq 1$; the class contains in particular the
linear damping $g\left( s\right) =s$ and all dampings with $g\left( s\right)
s\simeq \left\vert s\right\vert ^{p+1}$ near $0$, $1\leq p<3$. (iv) If moreover $g\left( s\right) s\geq m_{0}s^{2}$ for $\left\vert
s\right\vert \leq 1$ (for instance $g\left( s\right) =s$), Remark \ref%
{remark homogeneous} gives the homogeneous bound $E_{u}\left( t\right)
\leq \tilde{C}\mathcal{E}_{0}\left( 1+t\right) ^{-1}$.
\end{example}

\begin{example}
\label{example polynomial}Suppose $g\left( s\right) s\simeq |s|^{p+1}$, $%
0<\left\vert s\right\vert <1$, for some $p\geq 3$, and let $c_{1}>0$ be such
that $g\left( s\right) s\geq c_{1}\left\vert s\right\vert ^{p+1}$. We set $q=%
\frac{p+1}{2}\geq 2$ and $\varrho _{0}\left( s\right) =c_{1}s^{q}$ on $\left[
0,1\right] $, so that, as explained above, $\left( \ref{h defin}\right) $
holds, and (A4) holds with $s_{0}=1$ and $\beta _{0}=\frac{1}{q-1}=\frac{2}{%
p-1}\leq 1$. To simplify the notation we take $c_{1}=1$. Then $H^{\ast
}\left( y\right) =\left( q-1\right) \left( y/q\right) ^{q/\left( q-1\right)
} $ for $0\leq y\leq q$.

\emph{Weights given by the ODE.} Let $\beta >1$ and let $\varphi $ be the
solution of $\left( \ref{ode theorem 1}\right) $. Setting $\lambda =\frac{%
\beta \left( p-1\right) }{2}$, we get $\left( \varphi ^{\lambda }\right)
^{\prime }=\lambda \frac{p+1}{2}$, that is $\varphi \left( t\right) =\left(
\varphi ^{\lambda }\left( 0\right) +\lambda \frac{p+1}{2}t\right) ^{1/\lambda }$%
. Lemma \ref{lemma integrability} applies, and Corollary \ref{corollary ode}
gives $E_{u}(t)\leq \tilde{C}_{\beta }\left( 1+\mathcal{E}_{0}\right)
\left( t+1\right) ^{-\frac{2}{\beta \left( p-1\right) }}$.

\emph{Weights with a logarithmic correction.} Theorem \ref{main theorem}
allows better weights. Let $\varepsilon >0$, and set%
\begin{equation*}
a_{p}=\frac{2}{p-1}=\frac{1}{q-1}\in (0,1],\quad \gamma =\frac{\left(
1+\varepsilon \right) \left( p-1\right) }{2},\quad t_{p}=e^{\gamma +2},\quad
\ell \left( t\right) =\ln \left( t+t_{p}\right) ,
\end{equation*}%
\begin{equation*}
\chi \left( t\right) =\left( t+t_{p}\right) \ell \left( t\right) ^{-\gamma
},\quad \varphi \left( t\right) =\chi \left( t\right) ^{a_{p}},\quad t\geq 0.
\end{equation*}%
Since $\ell \geq \gamma +2$, we have%
\begin{equation*}
\chi ^{\prime }=\ell ^{-\gamma -1}\left( \ell -\gamma \right) >0,\quad \chi ^{\prime
\prime }=-\frac{\gamma \ell ^{-\gamma -2}\left( \ell -\gamma -1\right) }{t+t_{p}}<0.
\end{equation*}%
Hence $\varphi ^{\prime }=a_{p}\chi ^{a_{p}-1}\chi ^{\prime }>0$ and $%
\varphi ^{\prime \prime }=a_{p}\chi ^{a_{p}-1}\left( \left( a_{p}-1\right) 
\frac{\chi ^{\prime 2}}{\chi }+\chi ^{\prime \prime }\right) \leq 0$, since $%
a_{p}\leq 1$. Moreover $\frac{\chi ^{\prime }}{\chi }=\frac{\ell -\gamma }{%
\left( t+t_{p}\right) \ell }\leq \frac{1}{t+t_{p}}$ and $-\frac{\chi ^{\prime
\prime }}{\chi ^{\prime }}=\frac{\gamma \left( \ell -\gamma -1\right) }{\left(
t+t_{p}\right) \ell \left( \ell -\gamma \right) }\leq \frac{\gamma }{\left(
t+t_{p}\right) \ell }\leq \frac{1}{t+t_{p}}$, so that%
\begin{equation*}
0\leq -\frac{\varphi ^{\prime \prime }}{\varphi ^{\prime }}=\left(
1-a_{p}\right) \frac{\chi ^{\prime }}{\chi }-\frac{\chi ^{\prime \prime }}{%
\chi ^{\prime }}\leq \frac{2}{t_{p}}.
\end{equation*}%
Finally $\varphi \left( t\right) \rightarrow \infty $ and $\frac{\varphi
^{\prime }}{\varphi }=a_{p}\frac{\chi ^{\prime }}{\chi }\leq \frac{a_{p}}{%
t+t_{p}}\rightarrow 0$. Thus $\varphi $ is an admissible weight.

Let $\kappa >0$ and let $t_{\kappa }\geq 0$ be such that $\kappa a_{p}\leq
q\left( t_{\kappa }+t_{p}\right) $. For $t\geq t_{\kappa }$ we have $0\leq
\kappa \frac{\varphi ^{\prime }}{\varphi }\leq \frac{\kappa a_{p}}{t+t_{p}}%
\leq q$, and, since $H^{\ast }$ is nondecreasing on $\left[ 0,q\right] $ and 
$\frac{q}{q-1}=qa_{p}$,%
\begin{equation*}
\varphi \left( t\right) H^{\ast }\left( \kappa \frac{\varphi ^{\prime
}\left( t\right) }{\varphi \left( t\right) }\right) \leq \left( q-1\right)
\left( \frac{\kappa a_{p}}{q}\right) ^{qa_{p}}\chi \left( t\right)
^{a_{p}}\left( t+t_{p}\right) ^{-qa_{p}}=\left( q-1\right) \left( \frac{%
\kappa a_{p}}{q}\right) ^{qa_{p}}\frac{\ell \left( t\right) ^{-\left(
1+\varepsilon \right) }}{t+t_{p}},
\end{equation*}%
because $a_{p}\left( 1-q\right) =-1$ and $\gamma a_{p}=1+\varepsilon $.
Since $\dint_{t_{\kappa }}^{\infty }\frac{\ell \left( t\right) ^{-\left(
1+\varepsilon \right) }}{t+t_{p}}dt=\frac{\ell \left( t_{\kappa }\right)
^{-\varepsilon }}{\varepsilon }<\infty $, the condition $\left( \ref{beta
assumption 1}\right) $ holds. Since $\left( \varphi \left( t\right) \right)
^{-1}=\left( t+t_{p}\right) ^{-\frac{2}{p-1}}\ell \left( t\right)
^{1+\varepsilon }$, Theorem \ref{main theorem} gives%
\begin{equation*}
\begin{array}{l}
E_{u}(t)\leq \tilde{C}_{\varepsilon }\left( 1+\mathcal{E}_{0}\right)
\left( t+2\right) ^{-\frac{2}{p-1}}\left( \ln \left( t+2\right) \right)
^{1+\varepsilon },\qquad t\geq 0.%
\end{array}%
\end{equation*}%
This bound differs from the rate $t^{-\frac{2}{p-1}}$ of the scalar damped
wave equation by a logarithmic factor only, and it is better than the bound
obtained with the ODE weights. In the borderline case $p=3$, that is $%
g\left( s\right) s\simeq s^{4}$, which is not covered by Example \ref%
{example linear like}, we obtain $\left( t+2\right) ^{-1}\left( \ln \left(
t+2\right) \right) ^{1+\varepsilon }$ for every $\varepsilon >0$.
\end{example}

\begin{example}
\label{example sublinear}(Sublinear dampings.) Let $0<p<1$ and assume that
there exist $c_{1},c_{2}>0$ such that%
\begin{equation*}
g\left( s\right) s\geq c_{1}\left\vert s\right\vert ^{p+1}\text{\quad and\quad 
}\left\vert g\left( s\right) \right\vert \leq c_{2}\left\vert s\right\vert
^{p},\qquad \left\vert s\right\vert \leq 1,
\end{equation*}%
for instance $g\left( s\right) =\left\vert s\right\vert ^{p-1}s$ near $0$.
Such a $g$ is not linearly bounded near the origin, and $g\left( s\right)
^{2}$ is much larger than $g\left( s\right) s$ there. We set%
\begin{equation*}
q=\frac{p+1}{2p}>1,\qquad x_{1}=\max_{\left\vert s\right\vert \leq 1}g\left(
s\right) s,
\end{equation*}%
and we take $h\left( x\right) =\left( x/c_{1}\right) ^{1/q}$ on $\left[
0,x_{1}\right] $, extended by its tangent line for $x\geq x_{1}$; $h$ is
concave, strictly increasing and linear at infinity, and $h^{-1}\left(
y\right) =c_{1}y^{q}$ near $0$.

\emph{Condition (\ref{h defin}).} For $\left\vert s\right\vert \leq 1$ we
have $s^{2}\leq \left\vert s\right\vert ^{2p}$, hence $s^{2}+g\left(
s\right) ^{2}\leq \left( 1+c_{2}^{2}\right) \left\vert s\right\vert ^{2p}$,
while $h\left( g\left( s\right) s\right) \geq \left\vert s\right\vert
^{\left( p+1\right) /q}=\left\vert s\right\vert ^{2p}$. Thus $\left( \ref{h
defin}\right) $ holds with $\epsilon _{0}=\frac{1}{1+c_{2}^{2}}$, and $h^{-1}$
has the same form as in Examples \ref{example linear like} and \ref{example
polynomial}, with the exponent $q$.

\emph{Case }$\frac{1}{3}<p<1$\emph{.} Then $1<q<2$. As in Example \ref%
{example linear like}, \textbf{(A4)} holds (for $s_{0}$ small) with $\beta
_{0}=\frac{1}{q-1}=\frac{2p}{1-p}$, the ODE $\left( \ref{ode theorem 1}%
\right) $ with $\beta =\beta _{0}$ gives an affine weight $\varphi \left(
t\right) =\varphi \left( 0\right) +\tilde{c}t$, $\tilde{c}>0$, condition $\left( \ref{beta assumption 1}\right) $
holds, and%
\begin{equation*}
E_{u}(t)\leq \tilde{C}\left( 1+\mathcal{E}_{0}\right) \left( t+1\right)
^{-1},\qquad t\geq 0.
\end{equation*}

\emph{Case }$0<p\leq \frac{1}{3}$\emph{.} Then $q\geq 2$, and the weights
with a logarithmic correction of Example \ref{example polynomial}, in which
only the exponent $q$ enters (with $a_{p}$ replaced by $\frac{1}{q-1}=\frac{2p}{1-p}$ and $%
\gamma =\left( 1+\varepsilon \right) \left( q-1\right) $), give, for every $%
\varepsilon >0$,%
\begin{equation*}
E_{u}(t)\leq \tilde{C}_{\varepsilon }\left( 1+\mathcal{E}_{0}\right) \left(
t+2\right) ^{-\frac{2p}{1-p}}\left( \ln \left( t+2\right) \right)
^{1+\varepsilon },\qquad t\geq 0.
\end{equation*}

\emph{Comparison.} Written in our notation, \cite[Theorem 2.1]{NB} gives
for $g\left( s\right) s\simeq \left\vert s\right\vert ^{p+1}$ the rate $%
t^{-2p/\left( p+1\right) }$. Since $\frac{2p}{p+1}<1$ and $\frac{2p}{p+1}<%
\frac{2p}{1-p}$, the rates above are faster in both cases.
\end{example}

\begin{example}
\label{example:exp at origin}Assume that $g\left( s\right) s\simeq
s^{2}e^{-1/s^{2}}$, $0<\left\vert s\right\vert <1$, and let $c_{1}>0$ be
such that $g\left( s\right) s\geq c_{1}s^{2}e^{-1/s^{2}}$ for $0<\left\vert
s\right\vert <1$. We set%
\begin{equation*}
\begin{array}{c}
\varrho \left( s\right) =s\exp (-1/s)\text{ and }h^{-1}=c_{1}\varrho \text{ on }%
\left( 0,1\right) .%
\end{array}%
\end{equation*}%
Then $h\left( g\left( s\right) s\right) \geq h\left( c_{1}\varrho \left(
s^{2}\right) \right) =s^{2}$, and since $\left\vert g\left( s\right)
\right\vert \leq M_{1}\left\vert s\right\vert $, the condition $\left( \ref%
{h defin}\right) $ holds. Moreover $\varrho ^{\prime \prime }\left( s\right)
=s^{-3}e^{-1/s}>0$, $\frac{\varrho ^{\prime }\left( s\right) }{s\varrho ^{\prime
\prime }\left( s\right) }=s^{2}+s\leq 1$ for $0<s\leq s_{0}$ with $s_{0}\leq 
\frac{\sqrt{5}-1}{2}$, and $s^{i-1}\varrho ^{\left( i\right) }\left( s\right)
\rightarrow 0$ as $s\rightarrow 0$ for $i=1,2$. Thus (A4) holds with $\beta
_{0}=1$, and the condition $\left( \ref{doubling}\right) $ holds since $%
\frac{\varrho ^{\prime }\left( Cs\right) }{\varrho ^{\prime }\left( s\right) }%
\rightarrow \infty $ as $s\rightarrow 0$ for $C>1$. To simplify the notation
we take $c_{1}=1$; this does not affect the rate. We use the ODE 
\begin{equation*}
\begin{array}{l}
\dfrac{d\varphi }{dt}-\varphi \varrho ^{\prime }\left( \varphi ^{-\beta
}\right) =0,%
\end{array}%
\end{equation*}%
where $\beta $ is any real number greater than $1.$ Here $\varrho ^{\prime
}\left( s\right) =e^{-1/s}\left( 1+\frac{1}{s}\right) $. Setting $y=\varphi
^{\beta }\geq 1$, we get $y^{\prime }=\beta y\varrho ^{\prime }\left(
1/y\right) =\beta y\left( 1+y\right) e^{-y}$, so that $z=e^{y}$ satisfies $%
z^{\prime }=\beta y\left( 1+y\right) \geq 2\beta $. Hence $y\left( t\right)
\geq \ln \left( e^{y\left( 0\right) }+2\beta t\right) $. Since $%
E_{u}\left( t\right) \leq C\left( 1+\mathcal{E}_{0}\right) y^{-1/\beta
}\left( t\right) $, we obtain 
\begin{equation*}
\begin{array}{l}
E_{u}(t)\leq \tilde{C}_{\beta }\left( 1+\mathcal{E}_{0}\right) \left( \ln
\left( t+2\right) \right) ^{-1/\beta },\qquad t\geq 0.%
\end{array}%
\end{equation*}
\end{example}

\begin{example}
\label{example:exp exp at origin}Assume that $g\left( s\right) s\simeq
s^{2}e^{-e^{1/s^{2}}}$, $0<\left\vert s\right\vert <1$. As in Example \ref%
{example:exp at origin}, we take $h^{-1}=c_{1}\varrho $ near $0$, where 
\begin{equation*}
\begin{array}{c}
\varrho \left( s\right) =s\exp (-\exp \left( 1/s\right) )\text{, for }0<s<1,%
\end{array}%
\end{equation*}%
and $c_{1}>0$ is such that $g\left( s\right) s\geq c_{1}\varrho \left(
s^{2}\right) $. A direct computation gives $\frac{\varrho ^{\prime }\left(
s\right) }{s\varrho ^{\prime \prime }\left( s\right) }\rightarrow 0$ and $%
s^{i-1}\varrho ^{\left( i\right) }\left( s\right) \rightarrow 0$ ($i=1,2$) as $%
s\rightarrow 0$, so that, for every $\beta _{0}>0$, (A4) holds for $s_{0}$
small enough (depending on $\beta _{0}$); we use it with $\beta _{0}=1$.
Moreover $\left( \ref{doubling}\right) $ holds. We take $c_{1}=1$. We use
the ODE 
\begin{equation*}
\begin{array}{l}
\dfrac{d\varphi }{dt}-\varphi \varrho ^{\prime }\left( \varphi ^{-\beta
}\right) =0,%
\end{array}%
\end{equation*}%
where $\beta $ is any real number greater than $1$. Here $\varrho ^{\prime
}\left( s\right) =\exp (-e^{1/s})\left( 1+\frac{e^{1/s}}{s}\right) $.
Setting $y=\varphi ^{\beta }\geq 1$, we get $y^{\prime }=\beta y\exp
(-e^{y})\left( 1+ye^{y}\right) $, so that $z=\exp \left( e^{y}\right) $
satisfies $z^{\prime }=\beta ye^{y}\left( 1+ye^{y}\right) \geq \beta $.
Hence $y\left( t\right) \geq \ln \ln \left( z\left( 0\right) +\beta t\right) 
$, with $z\left( 0\right) \geq e^{e}$, and we obtain 
\begin{equation*}
\begin{array}{l}
E_{u}(t)\leq \tilde{C}_{\beta }\left( 1+\mathcal{E}_{0}\right) \left( \ln
\ln \left( t+e^{2}\right) \right) ^{-1/\beta },\qquad t\geq 0.%
\end{array}%
\end{equation*}
\end{example}

\begin{remark}
\label{remark log weights}In Examples \ref{example:exp at origin} and \ref%
{example:exp exp at origin} we used the weights given by the ODE $\left( \ref%
{ode theorem 1}\right) $ with $\beta >1$. As in Example \ref{example
polynomial}, Theorem \ref{main theorem} allows weights with logarithmic
corrections. For instance, in Example \ref{example:exp at origin}, the
choice $\beta =1$ gives $\varphi \left( t\right) \simeq \ln t$, for which
the integral in $\left( \ref{beta assumption 1}\right) $ diverges only like $%
\ln \ln t$; we expect that a weight of the form $\varphi \left( t\right)
=\ln \left( t+e^{e}\right) \left( \ln \ln \left( t+e^{e}\right) \right)
^{-\gamma }$, $\gamma >1$, is admissible and satisfies $\left( \ref{beta
assumption 1}\right) $, which would give the bound $\left( \ln t\right)
^{-1}\left( \ln \ln t\right) ^{\gamma }$. We do not pursue the details here.
\end{remark}

\section{Preliminaries}
\label{sec prelim}

We write $\left\Vert \cdot \right\Vert $ for the norm of $L^{2}\left( \Omega
\right) $, $\Omega _{R}=\Omega \cap B_{R}$, and%
\begin{equation}
D\left( t\right) =\int_{\Omega }a\left( x\right) \rho \left( x,\partial
_{t}u\right) \partial _{t}u\,dx\geq 0.  \label{eq sigma}
\end{equation}

\noindent \textbf{Solutions.} With $\left( \ref{eq sigma}\right) $, the
energy identity $\left( \ref{energy identity}\right) $ reads $%
E_{u}\left( t\right) +\int_{s}^{t}D\left( \tau \right) d\tau =E_{u}\left(
s\right) $, so that $E_{u}^{\prime }=-D$ a.e. For data in $\left( H^{2}\cap
H_{0}^{1}\right) \times H_{0}^{1}$, the regularity stated in Section \ref%
{sec setting} justifies the computations of Section \ref{sec proof}. All the
estimates of Section \ref{sec proof} involve only $E_{u}$, $\left\Vert
u\left( t\right) \right\Vert $ and $\left\Vert u_{0}\right\Vert $, which
depend continuously on the data in $H_{0}^{1}\times L^{2}$ on bounded time
intervals (by the continuous dependence on the data and $u\left(
t\right) =u_{0}+\int_{0}^{t}\partial _{t}u$), so they extend by density to all data in 
$H_{0}^{1}\left( \Omega \right) \times L^{2}\left( \Omega \right) $. Finally 
$u$ solves $\partial _{t}^{2}u-\Delta u=F$ with $F=-a\rho \left(
x,\partial _{t}u\right) $, $\left\vert F\right\vert ^{2}\leq \left\Vert
a\right\Vert _{\infty }a\rho ^{2}$.

\noindent \textbf{Local Poincar\'{e} inequality.} For every $R>0$ there is $%
C_{R}$ such that%
\begin{equation}
\int_{\Omega _{R}}\left\vert v\right\vert ^{2}dx\leq C_{R}\int_{\Omega
}\left\vert \nabla v\right\vert ^{2}dx,\qquad v\in H_{0}^{1}\left( \Omega
\right) .  \label{poincare}
\end{equation}%
For $d\geq 3$ this follows from the Sobolev embedding, for $d=2$ from the
fact that $O$ has non-empty interior, and for $d=1$ from $v=0$ on $\Gamma $, applied on each component of $\Omega $. Let $R_{1}=\max \left( L,r_{0}\right) $ and $Q\left( t\right)
=\int_{\Omega \backslash B_{L}}a\left\vert u\left( t\right) \right\vert
^{2}dx$. Since $a\geq a_{0}$ on $\Omega \backslash B_{R_{1}}\subset \Omega
\backslash B_{L}$ and on $\Omega \backslash B_{r_{0}}$,%
\begin{equation}
\left\Vert u\right\Vert ^{2}\leq C_{R_{1}}\left\Vert \nabla u\right\Vert
^{2}+\frac{Q}{a_{0}},\qquad \left\Vert \partial _{t}u\right\Vert ^{2}\leq
\int_{\Omega _{r_{0}}}\left\vert \partial _{t}u\right\vert ^{2}dx+\frac{1}{%
a_{0}}\int_{\Omega }a\left\vert \partial _{t}u\right\vert ^{2}dx.
\label{split L2}
\end{equation}

\begin{lemma}
\label{lemma pointwise}Let $c_{\ast }=\left( 1+M^{2}\right) /m$. For all $%
x\in \Omega $ and $y\in \mathbb{R}$, the following hold. (i) $\rho \left( x,y\right) y\geq 0$; (ii) if $%
\left\vert x\right\vert >L$ or $\left\vert y\right\vert \geq 1$, then $%
y^{2}+\rho \left( x,y\right) ^{2}\leq c_{\ast }\rho \left( x,y\right) y$;
(iii) if $\left\vert x\right\vert \leq L$ and $\left\vert y\right\vert <1$,
then $\epsilon _{0}\left( y^{2}+\rho \left( x,y\right) ^{2}\right) \leq
h\left( \rho \left( x,y\right) y\right) $; (iv) if $g$ is linearly bounded
near the origin, then $\rho \left( x,y\right) ^{2}\leq \max \left(
M,M_{1}\right) \rho \left( x,y\right) y$ for all $x$, $y$.
\end{lemma}

\begin{proof}
(i) holds since $g$ and $y\mapsto c_{0}y$ are nondecreasing and vanish at $0$%
. (ii) By $\left( \ref{g first case}\right) $ and $m\leq c_{0}\leq M$, we
have $my^{2}\leq \rho y\leq My^{2}$ in both cases; hence $\left\vert \rho
\right\vert \leq M\left\vert y\right\vert $, $\rho ^{2}\leq M^{2}y^{2}\leq
\frac{M^{2}}{m}\rho y$ and $y^{2}\leq \frac{1}{m}\rho y$. (iii) is $\left( 
\ref{h defin}\right) $. (iv) For $\left\vert x\right\vert \leq L$, $%
\left\vert y\right\vert \leq 1$, $\rho ^{2}=\left\vert g\left( y\right)
\right\vert \left\vert g\left( y\right) \right\vert \leq M_{1}\left\vert
y\right\vert \left\vert g\left( y\right) \right\vert =M_{1}\rho y$; in the
other cases we use $\left\vert \rho \right\vert \leq M\left\vert
y\right\vert $ from (ii).
\end{proof}

\begin{lemma}
\label{lemma weights}Let $\varphi $ be admissible and $T>0$. Then $%
e^{-M_{\varphi }T}\varphi ^{\prime }\left( t\right) \leq \varphi ^{\prime
}\left( s\right) \leq \varphi ^{\prime }\left( t\right) $ for $0\leq t\leq
s\leq t+T$, and $\int_{t}^{\infty }\left\vert \varphi ^{\prime \prime
}\right\vert ds\leq \varphi ^{\prime }\left( t\right) $.
\end{lemma}

\begin{proof}
$0\leq -\varphi ^{\prime \prime }/\varphi ^{\prime }\leq M_{\varphi }$;
integrate. Since $\varphi ^{\prime \prime }\leq 0<\varphi ^{\prime }$, $%
\int_{t}^{\infty }\left\vert \varphi ^{\prime \prime }\right\vert =\varphi
^{\prime }\left( t\right) -\lim_{\infty }\varphi ^{\prime }\leq \varphi
^{\prime }\left( t\right) $.
\end{proof}

In the lemma below we show that the solution of $\left( \ref{ode theorem 1}%
\right) $ is an admissible weight.

\begin{lemma}
\label{proposition phi} We assume that the assumption (A4) holds. Let $\beta
\geq \beta _{0}$ and let $\varphi $ be the solution of the following ODE%
\begin{equation}
\begin{array}{c}
\dfrac{d\varphi }{dt}-\varphi \left( h^{-1}\right) ^{\prime }\left( \varphi
^{-\beta }\right) =0,~0<\varphi ^{-\beta }\left( 0\right) \leq s_{0}.%
\end{array}
\label{phi equation}
\end{equation}%
Then $\varphi $ is defined on $\mathbb{R}_{+}$ and is an admissible weight,
with $M_{\varphi }=\beta \underset{0<s\leq s_{0}}{\sup }s\left(
h^{-1}\right) ^{\prime \prime }\left( s\right) <\infty $. Moreover, the
function $t\mapsto \frac{\varphi ^{\prime }\left( t\right) }{\varphi \left(
t\right) }=\left( h^{-1}\right) ^{\prime }\left( \varphi ^{-\beta }\left(
t\right) \right) $ is non-increasing.
\end{lemma}

\begin{proof}
Since $h^{-1}$ is strictly convex on $\left[ 0,s_{0}\right] $ with $\left(
h^{-1}\right) ^{\prime }\left( 0\right) =0$, we have $\left( h^{-1}\right)
^{\prime }>0$ on $(0,s_{0}]$. Hence, as long as it exists, $\varphi $ is
increasing, so that%
\begin{equation}
\begin{array}{c}
0<\varphi ^{-\beta }\left( t\right) \leq \varphi ^{-\beta }\left( 0\right)
\leq s_{0}.%
\end{array}
\label{phi t beta bound}
\end{equation}%
Since $\left( h^{-1}\right) ^{\prime }\in C^{1}\left( (0,s_{0}]\right) $,
the right-hand side of $\left( \ref{phi equation}\right) $ is a $C^{1}$
function of $\varphi $ on $[\varphi \left( 0\right) ,\infty )$; thus the
solution is unique and of class $C^{2}$ on its maximal interval of
existence. Moreover $0<\varphi ^{\prime }\leq \left( h^{-1}\right) ^{\prime
}\left( s_{0}\right) \varphi $, so $\varphi $ cannot blow up in finite time
and it is defined on $\mathbb{R}_{+}$. Differentiating $\left( \ref{phi
equation}\right) $, we obtain%
\begin{equation}
\begin{array}{c}
\varphi ^{\prime \prime }\left( t\right) =\varphi ^{\prime }\left( t\right)
\left( \left( h^{-1}\right) ^{\prime }\left( \varphi ^{-\beta }\left(
t\right) \right) -\beta \varphi ^{-\beta }\left( t\right) \left(
h^{-1}\right) ^{\prime \prime }\left( \varphi ^{-\beta }\left( t\right)
\right) \right) ,%
\end{array}
\label{concave phi}
\end{equation}%
for all $t\in \mathbb{R}_{+}$. By $\left( \ref{assumption2}\right) $, the
fact that $\beta \geq \beta _{0}$ and $\left( \ref{phi t beta bound}\right) $%
, we get $\varphi ^{\prime \prime }\leq 0$; this is (i) of Definition \ref%
{def admissible}.

\emph{Property (ii).} Since $h^{-1}\in C^{2}\left( (0,s_{0}]\right) $ is
convex, the function $s\mapsto s\left( h^{-1}\right) ^{\prime \prime }\left(
s\right) $ is continuous and non-negative on $(0,s_{0}]$, and it tends to $0$
as $s\rightarrow 0^{+}$ by $\left( \ref{assumption1}\right) $ with $i=2$.
Hence $M_{\varphi }<\infty $, and $\left( \ref{concave phi}\right) $ gives $%
-\varphi ^{\prime \prime }\leq \beta \varphi ^{-\beta }\left( h^{-1}\right)
^{\prime \prime }\left( \varphi ^{-\beta }\right) \varphi ^{\prime }\leq
M_{\varphi }\varphi ^{\prime }$.

\emph{Property (iii).} Since $\varphi $ is increasing, the limit $\ell =%
\underset{t\rightarrow \infty }{\lim }\varphi \left( t\right) $ exists in $%
(\varphi \left( 0\right) ,\infty ]$. If $\ell <\infty $, then $\varphi
^{\prime }\left( t\right) \geq \varphi \left( 0\right) \left( h^{-1}\right)
^{\prime }\left( \ell ^{-\beta }\right) >0$ for all $t\geq 0$, which
contradicts the boundedness of $\varphi $. Thus $\varphi \left( t\right)
\rightarrow \infty $. Since $\left( h^{-1}\right) ^{\prime }$ is
nondecreasing and $\varphi $ is increasing, the function $\frac{\varphi
^{\prime }}{\varphi }=\left( h^{-1}\right) ^{\prime }\left( \varphi ^{-\beta
}\right) $ is non-increasing, and it tends to $0$ by $\left( \ref%
{assumption1}\right) $ with $i=1$.
\end{proof}

\section{Observability}
\label{sec obs}

We use the observability estimate of \cite[Proposition 2]{D2018}. It is
stated there with a weight $\psi \left( q\left( x\right) +s\right) $, $%
q\left( x\right) =\left( 1+\left\vert x\right\vert ^{2}\right) ^{1/2}$, and
contains the additional term $\int \int \frac{\left( \psi ^{\prime }\right)
^{2}}{\psi }a\left\vert u\right\vert ^{2}$; we use it with a constant weight 
$\psi \equiv 1$, for which this term vanishes. The assumptions of \cite%
{D2018} are satisfied: $a\geq a_{0}$ for $\left\vert x\right\vert \geq
r_{0}$ by \textbf{(A1)}, and, since $a$ is continuous, \textbf{(A2)} and a
compactness argument on the generalized bicharacteristic flow \cite{MS,blr}
give $\varepsilon _{1}\in \left( 0,a_{0}\right] $ such that the set $\left\{
a>\varepsilon _{1}\right\} $ satisfies the geometric control condition.

\begin{proposition}
\label{proposition onservability global copy(1)}Assume \textbf{(A1)} and 
\textbf{(A2)}, and let $R_{0}\geq r_{0}+1$. There exists $T>0$, depending
only on the geometric control condition, such that for every $\delta >0$
there are $t_{0}>0$ and $C=C\left( T,\delta ,R_{0}\right) >0$ such that for all $\left(
u_{0},u_{1}\right) \in H_{0}^{1}\left( \Omega \right) \times L^{2}\left(
\Omega \right) $ and all $f\in L_{loc}^{2}\left( \mathbb{R}_{+},L^{2}\left(
\Omega \right) \right) $, the solution of 
\begin{equation*}
\left\{ 
\begin{array}{lc}
\partial _{t}^{2}u-\Delta u=f\left( t,x\right) & \text{in }\mathbb{R}%
_{+}\times \Omega , \\ 
u=0 & \text{on }\mathbb{R}_{+}\times \Gamma , \\ 
u\left( 0,x\right) =u_{0}\quad \text{ and }\quad \partial _{t}u\left(
0,x\right) =u_{1}, & 
\end{array}%
\right. 
\end{equation*}%
verifies, for all $t\geq t_{0}$,%
\begin{multline}
\int_{t}^{t+T}\int_{\Omega \cap B_{R_{0}}}\left( \left\vert u\right\vert
^{2}+\left\vert \nabla u\right\vert ^{2}+\left\vert \partial
_{t}u\right\vert ^{2}\right) dxds\leq C\int_{t}^{t+T}\int_{\Omega }\left(
a\left( x\right) \left\vert \partial _{t}u\right\vert ^{2}+\left\vert
f\left( s,x\right) \right\vert ^{2}\right) dxds  \label{observability} \\
+\delta \int_{t}^{t+T}\int_{\Omega }\left( \left\vert \nabla u\right\vert
^{2}+\left\vert \partial _{t}u\right\vert ^{2}\right) dxds.
\end{multline}
\end{proposition}

This is \cite[Proposition 2]{D2018} with $\psi \equiv 1$, $L=r_{0}+1$, $%
\varepsilon _{0}=\varepsilon _{1}$ and $\omega =\left\{ a>\varepsilon
_{1}\right\} $; there $T$ is any time such that $\left( \omega ,T\right) $
geometrically controls $\Omega $, and it is fixed before $\delta $. The
assumption $\sup \left\vert \psi ^{\prime \prime }/\psi ^{\prime
}\right\vert \leq K$ of \cite{D2018} is void for a constant weight, but it
is used there only to control the terms containing $\psi ^{\prime }$ and $%
\psi ^{\prime \prime }$ in the source term of the rescaled solutions; for $%
\psi \equiv 1$ these terms vanish and the proof (a contradiction argument
based on the unique continuation property \cite[Lemma 1]{D2018}) applies
verbatim. The unique continuation property \cite[Lemma 1]{D2018} is stated there for $\Omega =\mathbb{R}^{d}\backslash O$ with $O$
compact, $d\geq 1$, but its proof applies without change on a half-line: it
only uses a cut-off to $\Omega \cap B_{2L}$, which is then a bounded interval
or the union of two bounded intervals, the observability estimate in this bounded domain, and the fact
that a time independent solution $z\in H_{D}\left( \Omega \right) $ of $%
\Delta z=0$ vanishes, which on each half-line component of $\Omega $ follows from $z=0$
at its endpoint and $\partial _{x}z\in L^{2}\left( \Omega \right) $. The rest of the proof of \cite[Proposition 2]{D2018}, which follows 
\cite[Proof of Proposition 2]{D2016}, only uses the observability estimate
in bounded domains, Rellich's theorem, the local Poincar\'{e} inequality and
the finite speed of propagation, all of which hold when $d=1$. Hence Proposition \ref{proposition onservability global copy(1)}
also holds when $d=1$.

\begin{corollary}
\label{cor obs}Let $R_{0}=r_{0}+1$, let $\delta >0$ and let $T$, $t_{0}$ and $C$ be given by Proposition \ref{proposition onservability global copy(1)}. Then
for every admissible weight $\varphi $, every solution of the problem of
Proposition \ref{proposition onservability global copy(1)} and every $\tau
\geq t_{0}$,%
\begin{multline}
\int_{\tau }^{\tau +T}\varphi ^{\prime }\left( s\right) \int_{\Omega
_{R_{0}}}\left( \left\vert u\right\vert ^{2}+\left\vert \nabla u\right\vert
^{2}+\left\vert \partial _{t}u\right\vert ^{2}\right) dxds \\
\leq Ce^{M_{\varphi }T}\int_{\tau }^{\tau +T}\varphi ^{\prime }\left( s\right)
\int_{\Omega }\left( a\left\vert \partial _{t}u\right\vert ^{2}+\left\vert
f\right\vert ^{2}\right) dxds  \label{obs weighted} \\
+2\delta e^{M_{\varphi }T}\int_{\tau }^{\tau +T}\varphi ^{\prime }\left(
s\right) E_{u}\left( s\right) ds.
\end{multline}
\end{corollary}

\begin{proof}
By Lemma \ref{lemma weights}, $\varphi ^{\prime }\left( s\right) \leq
\varphi ^{\prime }\left( \tau \right) \leq e^{M_{\varphi }T}\varphi ^{\prime
}\left( s\right) $ for $s\in \left[ \tau ,\tau +T\right] $. Hence the left
hand side of $\left( \ref{obs weighted}\right) $ is at most $\varphi
^{\prime }\left( \tau \right) $ times the left hand side of $\left( \ref%
{observability}\right) $ with $t=\tau $; we bound the latter by $\left( \ref%
{observability}\right) $, write $\int_{\Omega }\left( \left\vert \nabla
u\right\vert ^{2}+\left\vert \partial _{t}u\right\vert ^{2}\right)
=2E_{u}$, and use $\varphi ^{\prime }\left( \tau \right) \leq e^{M_{\varphi
}T}\varphi ^{\prime }\left( s\right) $ in each integral on the right.
\end{proof}

\section{Proof of Theorem \protect\ref{main theorem}}
\label{sec proof}

We use the notation $\phi =\varphi ^{\prime }$ and $\Phi
=\varphi $, so that $\Phi ^{\prime }=\phi $ and $\phi ^{\prime }=\varphi
^{\prime \prime }\leq 0$. Let $u$ be the solution of $\left( \ref{system
intro}\right) $, $E=E_{u}$, and%
\begin{equation*}
G\left( t\right) =\int_{\Omega }a\left( \left\vert \partial _{t}u\right\vert
^{2}+\left\vert \rho \left( x,\partial _{t}u\right) \right\vert
^{2}\right) dx. 
\end{equation*}

\subsection{The Lyapunov functional}

\begin{proposition}
\label{prop X}Let $u$ be the solution of $\left( \ref{system intro}\right) $
with data in $\left( H^{2}\left( \Omega \right) \cap H_{0}^{1}\left( \Omega
\right) \right) \times H_{0}^{1}\left( \Omega \right) $, and set%
\begin{equation}
X\left( t\right) =\Phi \left( t\right) E\left( t\right) +\phi \left(
t\right) \mathcal{I}\left( t\right) ,\qquad \mathcal{I}\left( t\right)
=\int_{\Omega }u\partial _{t}u\,dx+\frac{c_{0}}{2}Q\left( t\right) ,
\label{X def}
\end{equation}%
with $Q=\int_{\Omega \backslash B_{L}}a\left\vert u\right\vert ^{2}dx$ and $%
C_{X}=\max \left( \frac{c_{0}a_{0}C_{R_{1}}}{2},\frac{2}{c_{0}a_{0}}\right) 
$.

\begin{enumerate}
\item $\mathcal{I}\left( t\right) \geq -C_{X}E\left( t\right) $; hence $%
X\left( t\right) \geq \left( \Phi \left( t\right) -C_{X}\phi \left( t\right)
\right) E\left( t\right) $.

\item There is $C_{2}>0$, independent of the data, such that for all $\tau
\geq t_{0}$,%
\begin{equation}
X\left( \tau +T\right) -X\left( \tau \right) +\frac{1}{2}\int_{\tau }^{\tau
+T}\phi E\,ds+\int_{\tau }^{\tau +T}\Phi D\,ds\leq C_{2}\int_{\tau }^{\tau
+T}\phi G\,ds+C_{X}E\left( 0\right) \int_{\tau }^{\tau +T}\left\vert \phi
^{\prime }\right\vert ds.  \label{X estimate}
\end{equation}
\end{enumerate}
\end{proposition}

\begin{proof}
1. By $\left( \ref{split L2}\right) $, $\left\vert \int u\partial
_{t}u\right\vert \leq \frac{c_{0}a_{0}}{4}\left\Vert u\right\Vert ^{2}+%
\frac{1}{c_{0}a_{0}}\left\Vert \partial _{t}u\right\Vert ^{2}\leq \frac{%
c_{0}a_{0}C_{R_{1}}}{4}\left\Vert \nabla u\right\Vert ^{2}+\frac{c_{0}}{4}Q+%
\frac{1}{c_{0}a_{0}}\left\Vert \partial _{t}u\right\Vert ^{2}$, so $\mathcal{I}\geq \frac{c_{0}}{%
4}Q-C_{X}E\geq -C_{X}E$.

2. \emph{Derivative of }$X$. Using the equation, $\rho =c_{0}\partial _{t}u
$ on $\Omega \backslash B_{L}$ (by $\left( \ref{f linear}\right) $) and $%
Q^{\prime }=2\int_{\Omega \backslash B_{L}}au\partial _{t}u$, we get%
\begin{equation*}
\mathcal{I}^{\prime }=\left\Vert \partial _{t}u\right\Vert ^{2}-\left\Vert
\nabla u\right\Vert ^{2}-\int_{\Omega _{L}}ag\left( \partial _{t}u\right)
u\,dx, 
\end{equation*}%
the far field part of $-\int a\rho u$ being cancelled by $\frac{c_{0}}{2}%
Q^{\prime }$. Since $\left( \Phi E\right) ^{\prime }=\phi E-\Phi D$ and $%
\phi E+\phi \left( \left\Vert \partial _{t}u\right\Vert ^{2}-\left\Vert
\nabla u\right\Vert ^{2}\right) =-\phi E+2\phi \left\Vert \partial
_{t}u\right\Vert ^{2}$,%
\begin{equation*}
X^{\prime }=-\phi E+2\phi \left\Vert \partial _{t}u\right\Vert ^{2}-\Phi
D+\phi ^{\prime }\mathcal{I}-\phi \int_{\Omega _{L}}ag\left( \partial
_{t}u\right) u\,dx. 
\end{equation*}%
\emph{Term }$\phi ^{\prime }\mathcal{I}$. Since $\phi ^{\prime }\leq 0$,
part 1 and $E\leq E\left( 0\right) $ give $\phi ^{\prime }\mathcal{I}\leq
C_{X}\left\vert \phi ^{\prime }\right\vert E\left( 0\right) $.

\emph{Term with }$g$. By Young's inequality, $a^{2}\leq \left\Vert
a\right\Vert _{\infty }a$ and $\left( \ref{poincare}\right) $ with $R=L$,%
\begin{equation*}
\phi \left\vert \int_{\Omega _{L}}agu\right\vert \leq \frac{\phi }{8C_{L}}%
\int_{\Omega _{L}}\left\vert u\right\vert ^{2}+2C_{L}\left\Vert a\right\Vert
_{\infty }\phi \int_{\Omega }ag^{2}\leq \frac{1}{4}\phi E+2C_{L}\left\Vert
a\right\Vert _{\infty }\phi G. 
\end{equation*}%
\emph{Term }$2\phi \left\Vert \partial _{t}u\right\Vert ^{2}$. By $\left( %
\ref{split L2}\right) $, $2\phi \left\Vert \partial _{t}u\right\Vert
^{2}\leq \frac{2}{a_{0}}\phi G+2\phi \int_{\Omega _{R_{0}}}\left\vert
\partial _{t}u\right\vert ^{2}$. We integrate over $\left[ \tau ,\tau +T\right] $
and apply $\left( \ref{obs weighted}\right) $ to $u$, with $f=F=-a\rho
\left( x,\partial _{t}u\right) $ and $\delta =\frac{1}{16}e^{-M_{\varphi }T}$%
:%
\begin{equation*}
2\int_{\tau }^{\tau +T}\phi \int_{\Omega _{R_{0}}}\left\vert \partial
_{t}u\right\vert ^{2}\leq 2Ce^{M_{\varphi }T}\left( 1+\left\Vert
a\right\Vert _{\infty }\right) \int_{\tau }^{\tau +T}\phi G+\frac{1}{4}%
\int_{\tau }^{\tau +T}\phi E. 
\end{equation*}%
Collecting terms gives $\left( \ref{X estimate}\right) $ with $%
C_{2}=\frac{2}{a_{0}}+2C_{L}\left\Vert a\right\Vert _{\infty
}+2Ce^{M_{\varphi }T}\left( 1+\left\Vert a\right\Vert _{\infty }\right) $.
\end{proof}

\subsection{The nonlinear term}

Let $\Omega _{s}^{nl}=\left\{ x\in \Omega ;\left\vert x\right\vert \leq L,\
\left\vert \partial _{t}u\left( s,x\right) \right\vert <1\right\} $, $%
A_{L}=\int_{\Omega \cap \overline{B_{L}}}a\,dx$ and, if $A_{L}>0$, $Z\left(
s\right) =A_{L}^{-1}\int_{\Omega \cap \overline{B_{L}}}a\rho \partial
_{t}u\,dx\leq D\left( s\right) /A_{L}$. By Lemma \ref{lemma pointwise} (ii)
on $\Omega \backslash \Omega _{s}^{nl}$, (iii) on $\Omega _{s}^{nl}$, and
Jensen's inequality for the concave increasing function $h$ ($h\left(
0\right) =0$) with respect to the probability $A_{L}^{-1}a\,dx$ on $\Omega
\cap \overline{B_{L}}$,%
\begin{equation}
G\left( s\right) \leq c_{\ast }D\left( s\right) +\epsilon
_{0}^{-1}\int_{\Omega \cap \overline{B_{L}}}a\,h\left( \mathbf{1}_{\Omega
_{s}^{nl}}\rho \partial _{t}u\right) dx\leq c_{\ast }D\left( s\right) +%
\frac{A_{L}}{\epsilon _{0}}h\left( Z\left( s\right) \right)  \label{G split}
\end{equation}%
(if $A_{L}=0$ the last term is absent). Young's inequality with $x=h\left(
Z\right) $, $y=\kappa \phi /\Phi $ and $H\left( h\left( Z\right) \right) =Z$
gives $\phi h\left( Z\right) \leq \frac{\Phi }{\kappa }\left( Z+H^{\ast
}\left( \kappa \frac{\phi }{\Phi }\right) \right) $. We choose%
\begin{equation}
\kappa =\frac{4C_{2}}{\epsilon _{0}},  \label{kappa}
\end{equation}%
so that, using $A_{L}Z\leq D$,%
\begin{equation}
C_{2}\phi G\leq C_{2}c_{\ast }\phi D+\frac{1}{4}\Phi D+\frac{A_{L}}{4}\Phi
H^{\ast }\left( \kappa \frac{\varphi ^{\prime }}{\varphi }\right) .
\label{G final}
\end{equation}

\subsection{End of the proof}

By (iii) of Definition \ref{def admissible} there is $t_{1}\geq 0$ such that 
$C_{2}c_{\ast }\phi \leq \frac{1}{4}\Phi $ and $C_{X}\phi \leq \frac{1}{2}%
\Phi $ on $\left[ t_{1},\infty \right) $. Let $t_{\kappa }$ be given by $%
\left( \ref{beta assumption 1}\right) $ for $\left( \ref{kappa}\right) $ and 
$t_{2}=\max \left( t_{0},t_{1},t_{\kappa }\right) $; $t_{2}$ does not depend
on the data. For $\tau \geq t_{2}$, $\left( \ref{X estimate}\right) $ and $%
\left( \ref{G final}\right) $ give%
\begin{equation*}
X\left( \tau +T\right) +\frac{1}{2}\int_{\tau }^{\tau +T}\phi E\,ds\leq
X\left( \tau \right) +C_{X}E\left( 0\right) \int_{\tau }^{\tau +T}\left\vert
\phi ^{\prime }\right\vert ds+\frac{A_{L}}{4}\int_{\tau }^{\tau +T}\varphi
H^{\ast }\left( \kappa \frac{\varphi ^{\prime }}{\varphi }\right) ds. 
\end{equation*}%
By Proposition \ref{prop X} (1) and the choice of $t_{1}$, $X\geq \frac{1}{2}%
\Phi E\geq 0$ on $\left[ t_{2},\infty \right) $. Summing over $\tau =t_{2}+iT
$, $i=0,\ldots ,n-1$, and using Lemma \ref{lemma weights} and $H^{\ast }\geq
0$,%
\begin{equation}
\frac{1}{2}\int_{t_{2}}^{t_{2}+nT}\varphi ^{\prime }E\,ds\leq X\left(
t_{2}\right) +C_{X}\varphi ^{\prime }\left( 0\right) E\left( 0\right)
+K_{\varphi },\qquad K_{\varphi }=\frac{A_{L}}{4}\int_{t_{\kappa }}^{\infty
}\varphi H^{\ast }\left( \kappa \frac{\varphi ^{\prime }}{\varphi }\right)
ds<\infty .  \label{sum}
\end{equation}%
\emph{Bound on }$X\left( t_{2}\right) $. This is where $\left\Vert
u_{0}\right\Vert $ enters. Since $u\left( t_{2}\right)
=u_{0}+\int_{0}^{t_{2}}\partial _{t}u\,ds$ and $\left\Vert \partial
_{t}u\right\Vert ^{2}\leq 2E\left( 0\right) $, $%
\left\Vert u\left( t_{2}\right) \right\Vert ^{2}\leq 2\left\Vert
u_{0}\right\Vert ^{2}+4t_{2}^{2}E\left( 0\right) $, hence%
\begin{equation*}
X\left( t_{2}\right) \leq \varphi \left( t_{2}\right) E\left( 0\right)
+\varphi ^{\prime }\left( 0\right) \left( \frac{1+c_{0}\left\Vert
a\right\Vert _{\infty }}{2}\left\Vert u\left( t_{2}\right) \right\Vert
^{2}+E\left( 0\right) \right) \leq C_{4}\left( E\left( 0\right) +\left\Vert
u_{0}\right\Vert ^{2}\right) , 
\end{equation*}%
with $C_{4}$ depending only on $t_{2}$, $\varphi $, $c_{0}$, $\left\Vert
a\right\Vert _{\infty }$. Moreover $\int_{0}^{t_{2}}\varphi ^{\prime }E\leq
\varphi \left( t_{2}\right) E\left( 0\right) $. Letting $n\rightarrow \infty 
$ in $\left( \ref{sum}\right) $ (and using density, see Section \ref{sec prelim}),%
\begin{equation}
\int_{0}^{\infty }\varphi ^{\prime }\left( s\right) E\left( s\right) ds\leq
C_{5}\left( 1+\mathcal{E}_{0}\right) ,  \label{integral bound}
\end{equation}%
with $C_{5}$ independent of the data. Finally $\left( \varphi E\right)
^{\prime }=\varphi ^{\prime }E-\varphi D\leq \varphi ^{\prime }E$, so $%
\varphi \left( t\right) E\left( t\right) \leq \varphi \left( 0\right)
E\left( 0\right) +\int_{0}^{\infty }\varphi ^{\prime }E\leq C\left( 1+%
\mathcal{E}_{0}\right) $, which is $\left( \ref{energy decay rate}\right) $%
.\hfill $\square $

\begin{remark}
\label{remark homogeneous}\textrm{If moreover }$g$\textrm{\ is linearly bounded near the origin and }$g\left( s\right) s\geq m_{0}s^{2}$\textrm{\ for }$%
\left\vert s\right\vert \leq 1$\textrm{, then }$G\leq cD$\textrm{, the term }%
$K_{\varphi }$\textrm{\ disappears and the estimate is homogeneous: }$%
E_{u}\left( t\right) \leq C\mathcal{E}_{0}/\varphi \left( t\right) $\textrm{%
; with }$\varphi =1+t$\textrm{\ this is the rate }$t^{-1}$\textrm{\ known
for linear damping \cite{D2016}.}
\end{remark}

\begin{remark}
\label{remark linear control}\textrm{(When the linear part of the damping
controls the energy.) Assume that there exists a uniformly continuous
function }$0\leq b\leq a$\textrm{\ such that }$b=0$\textrm{\ on }$\left\{
\left\vert x\right\vert \leq L\right\} $\textrm{, }$b\geq b_{0}>0$\textrm{\
near infinity, and \textbf{(A2)} holds with }$\left\{ a>0\right\} $\textrm{\
replaced by }$\left\{ b>0\right\} $\textrm{. This is the case, for instance,
if }$\Omega =\mathbb{R}^{d}$\textrm{, }$d\geq 3$\textrm{, if the obstacle
is non-trapping (all generalized bicharacteristics leave every ball in
finite time, uniformly), and always when }$d=1$\textrm{, since on each half-line
component of the domain every generalized bicharacteristic is reflected at most once and
then goes to infinity. Then, for every }$g$\textrm{\ satisfying $\left( \ref{g first case}\right) $ which is linearly bounded near the origin, }$%
E_{u}\left( t\right) \leq C\mathcal{E}_{0}\left( 1+t\right) ^{-1}$\textrm{.
Indeed, in the proof of Proposition \ref{prop X} we split }$\left\Vert
\partial _{t}u\right\Vert ^{2}$\textrm{\ into }$\int_{\Omega
_{R_{2}}}\left\vert \partial _{t}u\right\vert ^{2}$\textrm{\ and }$%
a_{0}^{-1}\int_{\left\vert x\right\vert >R_{2}}a\left\vert \partial
_{t}u\right\vert ^{2}$\textrm{, with }$R_{2}=R_{1}+1$\textrm{, and we apply
the observability estimate with }$b$\textrm{\ in place of }$a$\textrm{\ and }%
$R_{0}=R_{2}$\textrm{. All the damping terms which appear are then }$%
\int_{\left\vert x\right\vert >L}a\left\vert \partial _{t}u\right\vert
^{2}\leq m^{-1}D$\textrm{\ and }$\int_{\Omega }a\rho ^{2}\leq \max \left(
M,M_{1}\right) D$\textrm{\ (Lemma \ref{lemma pointwise} (iv)), so that the term }$%
\int_{\Omega _{L}}a\left\vert \partial _{t}u\right\vert ^{2}$\textrm{, which
required the convexity argument, does not appear, and the proof of Remark 
\ref{remark homogeneous} applies with }$\varphi =1+t$\textrm{. This is the
analogue of the result of \cite{N-Kirchhoff}, where the damping is linearly
bounded from below on the region used to control the energy.}
\end{remark}

\section*{Declaration of generative AI and AI-assisted technologies in the
writing process}

During the preparation of this work the author used Claude (Anthropic) in
order to revise the presentation and search the related literature. After
using this tool, the author reviewed and edited the content as needed and
takes full responsibility for the content of the publication.

\end{document}